\documentclass[twoside,11pt]{article}
\usepackage{amsmath,amsthm}
\let\JMLRProof\proof
\let\endJMLRProof\endproof
\usepackage[preprint,nohyperref]{jmlr2e}
\usepackage[T1]{fontenc}
\usepackage{newtxtext,newtxmath}
\usepackage{bm}
\usepackage{booktabs}
\usepackage{placeins}
\usepackage{algorithm}
\usepackage{algpseudocode}
\usepackage{tabularx}
\usepackage{xcolor}
\usepackage{etoolbox}
\usepackage{microtype}
\usepackage[hidelinks]{hyperref}
\usepackage[capitalize,nameinlink]{cleveref}
\let\proof\JMLRProof
\let\endproof\endJMLRProof

\makeatletter
\def\theHALG@line{\thealgorithm.\arabic{ALG@line}}
\makeatother
\algrenewcommand{\algorithmicrequire}{\textbf{Input:}}
\algrenewcommand{\algorithmicensure}{\textbf{Output:}}
\newcolumntype{Y}{>{\raggedright\arraybackslash}X}
\newcolumntype{L}[1]{>{\raggedright\arraybackslash}p{#1}}
\newcommand{\R}{\mathbb{R}}
\newcommand{\tr}{^{\sf T}}
\newcommand{\m}[1]{\bm{#1}}
\newtheorem{assum}[theorem]{Assumption}
\crefname{assum}{Assumption}{Assumptions}
\crefname{remark}{Remark}{Remarks}

\newcommand{\revisioncolor}{\color{black}}
\newenvironment{revision}{\revisioncolor\ignorespaces}{\par}
\newcommand{\rev}[1]{{\revisioncolor#1}}
\AtBeginEnvironment{thebibliography}{\addtolength{\bibsep}{-2pt}}

\ShortHeadings{Full-Space Last-Iterate Convergence}{Wu, Yin and Dai}

\firstpageno{1}

\title{Full-Space Last-Iterate Convergence and Residual Taming for Decentralized Stochastic Subgradient Methods}

\author{
	\name Hao Wu \email wuhoo104@amss.ac.cn \\	
	\addr Academy of Mathematics and Systems Science,\\
	Chinese Academy of Sciences, Beijing 100190, China
	\AND
	\name Chao Yin \email yinchao@hhu.edu.cn \\
	\addr School of Mathematics, Hohai University,\\
	Nanjing 211100, Jiangsu, China
	\AND
	\name Yuhong Dai \email dyh@lsec.cc.ac.cn \\
	\addr Academy of Mathematics and Systems Science,\\
	Chinese Academy of Sciences, Beijing 100190, China\\
	School of Mathematical Sciences,\\	
	University of Chinese Academy of Sciences, Beijing 100049, China
}

\hypersetup{hidelinks,
	pdftitle={Full-Space Last-Iterate Convergence and Residual Taming for Decentralized Stochastic Subgradient Methods},
	pdfauthor={Hao Wu, Chao Yin, Yuhong Dai}}

\begin{document}
	\maketitle
	\raggedbottom
	\allowdisplaybreaks[2]
	\setlength{\abovedisplayskip}{6pt plus 2pt minus 1pt}
	\setlength{\belowdisplayskip}{6pt plus 2pt minus 1pt}
	\setlength{\abovedisplayshortskip}{3pt plus 1pt}
	\setlength{\belowdisplayshortskip}{4pt plus 1pt minus 1pt}
	\setlength{\jot}{3pt}
	
	\begin{abstract}
		\begin{revision}
In many practical optimization problems on unbounded domains, stochastic subgradient norms need not be uniformly bounded and
may grow with the distance from the minimizer, potentially destabilizing the iterates and making last-iterate convergence difficult to establish. In this paper, we study decentralized stochastic subgradient (DSG) methods on $\R^p$ with strongly convex, possibly nonsmooth local objectives, and analyse the expected objective gap at every node's last iterate. Under linear oracle growth, we prove that DSG with a suitably shifted \(1/(t+\gamma)\) stepsize remains stable without projection and attains an $\mathcal{O}(\log T/T)$ expected objective gap at every node after $T$ updates. For polynomial growth, we construct a taming rule that controls large residual updates while preserving a known strongly monotone component of the stochastic direction. The resulting residual-tamed DSG method attains the same rate for samplewise monotone residuals under suitable moment bounds. Both theoretical guarantees include the centralized case. Numerical experiments illustrate the stability and last-iterate behavior of the methods in the two growth regimes, as well as the efficiency of residual-tamed DSG compared with existing gradient-taming and gradient-clipping methods.
		\end{revision}
	\end{abstract}
	
	\begin{keywords}
		last-iterate convergence, decentralized optimization, stochastic subgradient method, growth conditions, taming method
	\end{keywords}
	
	\section{Introduction}\label{sec:introduction}
	\begin{revision}
		We study stochastic subgradient methods for a network of $n$ nodes
		that jointly solve
		\begin{equation}\label{eq:problem}
			\min_{\m z\in\R^p} F(\m z):=\frac1n\sum_{i=1}^n f_i(\m z),
		\end{equation}
		where each local objective $f_i:\R^p\to\R$ is $\mu$-strongly convex
		for some $\mu>0$ and may be nonsmooth. Sums of local objectives arise
		in signal estimation from measurements held by different sensors
		\citep{schizas2008consensus} and in decentralized learning from
		distributed data \citep{shi2015extra,lian2017decentralized}.
		Let $\m z^*$ minimize $F$ and let $F^*:=F(\m z^*)$.
		The nodes communicate over a fixed connected undirected graph.
		Let $\m x_i^t$ be the iterate at node $i$ after $t$ updates and
		$\m g_i^t$ a stochastic subgradient of $f_i$ evaluated at $\m x_i^t$.
		With stepsize $\alpha^t>0$ and weights $\widetilde W_{ij}$ for averaging
		the iterates of node $i$ and its neighbors, the decentralized
		stochastic subgradient (DSG) iteration is
		\begin{equation*}
			\m x_i^{t+1}=\sum_{j=1}^n\widetilde W_{ij}\m x_j^t-\alpha^t\m g_i^t,
			\qquad i=1,\ldots,n.
		\end{equation*}
		This is the stochastic version of the decentralized subgradient
		update of \citet{nedic2009distributed}. For $n=1$, it reduces to
		centralized stochastic subgradient descent. For a common convex
		constraint set, projected variants map each tentative update onto
		that set \citep{ram2010distributed}.

        {For example, nodes may collaboratively train a linear classifier
using locally stored labeled feature vectors
$(\m a_{ij},b_{ij})\in\R^p\times\{-1,1\}$.
With regularization weight $\lambda>0$, node $i$ has the local
objective
\begin{equation*}
    f_i(\m z)
    =\frac1{m_i}\sum_{j=1}^{m_i}
    \max\{0,1-b_{ij}\m a_{ij}\tr\m z\}
    +\frac{\lambda}{2}\|\m z\|^2.
\end{equation*}
Each local objective is strongly convex and possibly nonsmooth.
In decentralized nonsmooth stochastic optimization, classical
analyses often establish objective-gap bounds for time-averaged
iterates. When computation stops, node $i$ can directly use its
last parameter $\m x_i^T$ to classify a new feature vector
$\m a$ through the score $\m a\tr\m x_i^T$.
This motivates bounding
$\mathbb E[F(\m x_i^T)-F^*]$ at every node.}
        
		In the centralized setting, last-iterate guarantees on unbounded
		domains are available \citep{liu2024revisiting,vaidyan2026last}. For decentralized
		nonsmooth problems, \citet{dong2021nonergodic} analyzed the last local
		iterate of a stochastic proximal-gradient method on a compact domain.
		\textcolor{black}{For projected DSG with a strongly convex aggregate objective,
			\citet{wu2026optimal} obtained an $\mathcal O(\log T/T)$ expected
			objective gap at each node's last iterate with the standard stepsize
			$2/(\mu t)$. When $T$ is known in advance, their cooldown schedule
			improves this rate to $\mathcal O(1/T)$. Both results assume uniformly
			bounded local subgradients on the common closed convex constraint set
			and uniformly bounded conditional second moments of the stochastic
			directions along the iterates.}
        On \(\mathbb{R}^p\), strong convexity forces subgradient norms to grow at least linearly with distance from the local minimizer. Our first question is whether DSG without projection retains the \(O(\log T/T)\) expected objective-gap bound at each node’s last iterate under linear oracle growth.

	{In this classification example, each sample hinge-loss subgradient
has norm at most $\|\m a_{ij}\|$, while the regularizer contributes
$\lambda\m z$. The stochastic direction therefore has at most
linear growth.
Other learning objectives can produce superlinear growth even
with quadratic regularization. For example, the $q$-fair federated
learning objective raises each nonnegative local risk to the
power $q+1$, assigning greater weight to devices with larger
losses when $q>0$ \citep{li2020fair}.
For a nonnegative convex quadratic prediction risk $L_i$ and
$q=1$, quadratic regularization gives the strongly convex objective
$f_i(\m z)=\frac{\mu}{2}\|\m z\|^2+\frac12L_i(\m z)^2$,
whose gradient contains the potentially cubic term
$L_i(\m z)\nabla L_i(\m z)$.
Superlinear gradient growth also occurs in $\ell_r$ regression
with $r>2$ \citep{adil2019fast}.
Such growth can destabilize the original DSG method.
For the scalar quartic
$f(x)=\frac{\mu}{2}x^2+\frac14x^4$,
a gradient step can increase the distance to the minimizer
when $|x|$ is large.
Proposition~\ref{prop:divergence} establishes divergence under
a fixed shifted stepsize from sufficiently large
initial points.}
		
To handle superlinear growth, several clipping and taming methods rescale the sampled stochastic direction before updating the iterate. For instance, \citet{mai2021stability}
established mean-square distance bounds for clipped iterates
under polynomial oracle growth and a uniform higher-moment
bound on the noise.
The quartic example suggests treating different components of
the direction separately. Scaling the whole gradient attenuates
the linear term $\mu x$ when the cubic term $x^3$ is large,
whereas taming $x^3$ alone controls the residual update while
preserving the contribution of the quadratic regularizer.
This suggests separating the stochastic direction into a known
component of at most linear growth and a potentially
faster-growing residual.
We therefore propose a residual-tamed DSG method that leaves
the known component unchanged and applies taming only to
the residual. Although taming controls large residual updates, its scaling
factor depends on the sampled residual and can therefore
introduce bias \citep{koloskova2023revisiting}.
Our second question is whether this bias can be controlled
while achieving the same $\mathcal O(\log T/T)$
last-local-iterate objective-gap rate under polynomial
residual growth.

            \subsection{Our contributions}\label{sec:intro-contributions}
We answer both questions affirmatively. Our main contributions
are as follows.
\begin{enumerate}
    \item \textbf{Last-iterate guarantees under linear oracle growth.}
    For the original DSG method, we establish an
    $\mathcal O(\log T/T)$ expected objective gap at every
    node's last iterate under linear oracle growth and a finite
    initial second moment.
    A sufficiently shifted stepsize ensures stability,
    and a joint analysis of the iterate second moments and
    consensus error yields the last-iterate bound.

    \item \textbf{Residual taming under polynomial growth.}
    We propose a residual-tamed DSG method that preserves a known
    strongly monotone component of at most linear growth and
    applies taming only to the residual.
    The taming function controls large residual updates while
    allowing us to bound the resulting bias.
    For samplewise monotone residuals with polynomially growing
    second and third conditional moments, and a finite initial
    moment of suitable order, we establish uniform higher-moment
    bounds for the iterates.
    These bounds control the taming bias and yield an
    $\mathcal O(\log T/T)$ expected objective gap at every
    node's last iterate with a sufficiently shifted
    stepsize.
\end{enumerate}
Both methods also attain $\mathcal O(t^{-1})$ mean-square
distance bounds and $\mathcal O(t^{-2})$ mean-square consensus
bounds.
Numerical experiments illustrate the behavior of the methods
in the two growth regimes and compare residual taming with
full-direction taming.
		
		\subsection{Related work}\label{sec:intro-related}
		\paragraph{Centralized last-iterate results.}
		\citet{shamir2013stochastic} established
		an $\mathcal O(\log T/T)$ expected last-iterate rate for nonsmooth
		strongly convex objectives \textcolor{black}{assuming uniformly bounded oracle
			second moments along the iterates. In the centralized case ($n=1$),
			our linear-growth analysis derives this trajectory bound from a growth
			condition on the oracle and a finite initial second moment.}
		\citet{harvey2019tight} showed the logarithmic factor to be necessary
		for the standard stepsize in the worst case, and
		\citet{jain2021making} attained the optimal $\mathcal O(1/T)$ rate by
		choosing stepsizes based on the horizon. Stepsize schedules also play a
		role in last-iterate rates for least-squares regression
		\citep{ge2019step}. Under objective-dependent growth of the oracle second moment,
		\citet{grimmer2019convergence} obtained a bound for a weighted average. For the last iterate,
		\citet{liu2024revisiting} analyzed noncompact domains under bounded
		noise variance. A bound on the second moment that grows with distance
		is used by \citet{alacaoglu2025weaker} for stochastic Halpern iteration
		and by \citet{vaidyan2026last} for proximal and projected methods. The
		latter work gives an $\mathcal O(\log T/\sqrt T)$ anytime rate for
		convex objectives and an $\mathcal O(1/\sqrt T)$ rate when the horizon
		is known.
		
		\paragraph{Decentralized last-iterate results.}
	{In decentralized stochastic optimization, last-iterate mean-square
			distance bounds are available for smooth, strongly convex objectives
			\citep{pu2022sharp}. For nonsmooth objectives, convergence-rate
			analyses have often focused on objective gaps at time-averaged
			iterates, while guarantees for the last local iterate require
			further analysis. }For nonsmooth composite
		objectives on a compact set, \citet{dong2021nonergodic} obtained an
		$\mathcal O(\log T/T)$ rate at the last local iterate under strong
		convexity and an $\mathcal O(1/T)$ rate at a suffix average for the special case without the additional regularizer.
		For projected DSG, the cooldown schedule of \citet{wu2026optimal}
		extends the centralized schedule of \citet{jain2021making} to general
		segment lengths and stepsize scalings. The rates at each node's last iterate are $\mathcal O(1/\sqrt T)$
		for convex objectives and $\mathcal O(1/T)$ under strong convexity.
		
		\paragraph{Clipping and taming.}
		For oracles with faster growth, the stepsize schedule can be
		combined with a modification of the stochastic direction. In stochastic
		differential equations, tamed Euler schemes control superlinear drift
		\citep{hutzenthaler2012strong}. Semi-tamed schemes apply taming to the
		non-Lipschitz component
		\citep{zong2014semi}, and \citet{johnston2025taming} retain a
		dissipative component in interacting Langevin dynamics. In stochastic
		optimization, \citet{eisenmann2022sublinear} analyzed tamed SGD for
		strongly convex objectives with Lipschitz gradients in mean-square
		distance. For polynomial growth, \citet[Theorem~3]{mai2021stability}
		obtained a mean-square distance rate with clipping and a single oracle
		sample per iteration. \citet{lovas2023tusla} gave expected excess-risk
		bounds for tamed Langevin methods in nonconvex learning, and
		\citet{apidopoulos2026taming} established almost sure convergence of
		tamed SGD under generalized smoothness. Under heavy-tailed noise,
		\citet{liu2026clipped} proved high-probability last-iterate objective
		bounds for clipped SGD with Lipschitz or smooth objectives.
		\citet{yu2026smoothed} combined smoothed clipping and error feedback to
		obtain mean-square bounds for smooth strongly convex decentralized
		problems under symmetric heavy-tailed noise.
		
		\begin{table}[!t]
			\centering
			\caption{Comparison with existing relevant works.}
			\label{tab:intro-comparison}
			\small
			\setlength{\tabcolsep}{3pt}
			\renewcommand{\arraystretch}{1.08}
			\begin{tabularx}{\linewidth}{@{}Xccccccc@{}}
				\toprule
				\textbf{Reference}
				& \shortstack{\textbf{Decen-}\\\textbf{tralized}}
				& \shortstack{\textbf{Full}\\\textbf{space}}
				& \shortstack{\textbf{Last}\\\textbf{iterate}}
				& \shortstack{\textbf{Last-iterate}\\\textbf{objective gap}}
				& \shortstack{\textbf{Non-}\\\textbf{smooth}}
				& \textbf{Convexity}
				& \textbf{Growth} \\
				\midrule
				\citet{jain2021making}
				& $\times$ & $\times$ & $\checkmark$ & $\checkmark$
				& $\checkmark$ & SC & Bounded \\
				
				\citet{mai2021stability}
				& $\times$ & $\checkmark$ & $\checkmark$ & $\times$
				& $\checkmark$ & C & Polynomial \\
				
				\citeauthor{eisenmann2022sublinear}~(\citeyear{eisenmann2022sublinear})
				& $\times$ & $\checkmark$ & $\checkmark$ & $\checkmark$
				& $\times$ & SC & Linear \\
				
				\citet{vaidyan2026last}
				& $\times$ & $\checkmark$ & $\checkmark$ & $\checkmark$
				& $\checkmark$ & C & Linear \\
				
				\citeauthor{nedic2016stochastic}~(\citeyear{nedic2016stochastic})
				& $\checkmark$ & $\checkmark$ & $\times$ & $\times$
				& $\times$ & $\text{SC}^{+}$ & Linear \\
				
				\citet{dong2021nonergodic}
				& $\checkmark$ & $\times$ & $\checkmark$ & $\checkmark$
				& $\checkmark$ & $\text{SC}^{+}$ & Bounded \\
				
				\citet{pu2022sharp}
				& $\checkmark$ & $\checkmark$ & $\checkmark$ & $\times$
				& $\times$ & $\text{SC}^{+}$ & Linear \\
				
				\citet{wu2026optimal}
				& $\checkmark$ & $\times$ & $\checkmark$ & $\checkmark$
				& $\checkmark$ & SC & Bounded \\
				\midrule
				\textbf{This work (original DSG)}
				& $\checkmark$ & $\checkmark$ & $\checkmark$ & $\checkmark$
				& $\checkmark$ & \textbf{$\text{SC}^{+}$} & \textbf{Linear} \\
				
				\textbf{This work (tamed DSG)}
				& $\checkmark$ & $\checkmark$ & $\checkmark$ & $\checkmark$
				& $\checkmark$ & \textbf{$\text{SC}^{+}$} & \textbf{Polynomial} \\
				\bottomrule
			\end{tabularx}
			\par\smallskip
			\noindent\parbox{\linewidth}{\footnotesize
				``C'' denotes convexity, ``SC'' denotes strong convexity of the objective,
				and ``$\text{SC}^{+}$'' denotes strong convexity of each local objective.
				Growth describes how the root-mean-square norm of the stochastic
				direction grows with the query point. In the last row, it refers
				to the residual instead. 
				The objective-gap column records bounds directly established for
				the last iterate; for decentralized methods, this means the last
				local iterate. For smooth unconstrained strongly convex objectives,
				mean-square distance bounds can also be converted into
				objective-gap bounds.}
		\end{table}
		\FloatBarrier

	\end{revision}
	
	\section{Problem setting}\label{sec:setting}
	\paragraph{Notation}
	\rev{We write $[n]:=\{1,\ldots,n\}$ and use $\|\cdot\|$ for the
		Euclidean norm and its induced matrix norm. Let $\m 1_n$ be the
		$n$-vector of ones and $\m I_d$ the $d\times d$ identity matrix,
		with subscripts omitted when the dimensions are clear.}
	\rev{For vectors $\m v_i\in\R^p$, we write
		$\bar{\m v}:=n^{-1}\sum_{i=1}^n\m v_i$ for their mean and
		$\m v:=[\m v_1;\ldots;\m v_n]\in\R^{np}$ for their stacked vector.
		With $\widetilde{\m W}\in\R^{n\times n}$ the matrix of communication
		weights, the block mixing and averaging operators are
		$\m W:=\widetilde{\m W}\otimes\m I_p$ and
		$\m M:=n^{-1}\m 1_n\m 1_n\tr\otimes\m I_p$.}
	
	\begin{assum}\label{as:network}
		The entries of $\widetilde{\m W}$ are nonnegative, and $\widetilde{\m W}$ is symmetric and doubly stochastic. The communication graph is connected, and $\widetilde W_{ij}=0$ whenever $i\ne j$ and $\{i,j\}\notin\mathcal E$.
		Moreover, $\sigma:=\|\m W-\m M\|_2<1$.
	\end{assum}
	Consequently, $\m M\m W=\m W\m M=\m M$ and
	\begin{equation}\label{eq:mixing}
		\|(\m W-\m M)\m v\|
		\le\sigma\|(\m I-\m M)\m v\|.
	\end{equation}
	
	\begin{assum}\label{as:objective}
		Each $f_i:\R^p\to\R$ is finite-valued and $\mu$-strongly convex, but need not be differentiable. Problem~\eqref{eq:problem} has the unique minimizer $\m z^*$ and value $F^*:=F(\m z^*)$.
	\end{assum}
	
	For $\m h_i\in\partial f_i(\m z)$, strong convexity means
	\begin{equation}\label{eq:strong-convexity}
		f_i(\m v)\ge f_i(\m z)
		+\langle\m h_i,\m v-\m z\rangle
		+\frac\mu2\|\m v-\m z\|^2.
	\end{equation}
	Because all $f_i$ are continuous on $\R^p$, the subdifferential sum rule permits a selection $\m h_i^*\in\partial f_i(\m z^*)$ such that
	\begin{equation}\label{eq:balanced}
		\frac1n\sum_{i=1}^n\m h_i^*=\m{0}.
	\end{equation}
	\rev{We write $H_*^2:=n^{-1}\sum_i\|\m h_i^*\|^2$ for the mean
		squared norm of this selection.}
	\begin{revision}
		We denote the iterate at node $i$ after $t$ updates by $\m x_i^t$
		and the stacked vector by $\m x^t$. In iteration $t$, the sample $\xi_i^t$ at node $i$
		gives the stochastic direction $\m g_i(\m v,\xi_i^t)$ at query point $\m v$.
		The history before these samples are drawn is
		$\mathcal F_t:=\sigma(\m x^0,\{\xi_i^s:0\le s<t,\ i\in[n]\})$.
		The local iterates, and therefore queries computed from them, are
		$\mathcal F_t$-measurable. The oracle conditions are given conditional
		on that history, allowing dependence among samples at different nodes.
	\end{revision}
	
	\paragraph{Preliminary identities and inequalities}
	For a convex function $\Phi$, vectors $\{\m{v}_i\}$, nonnegative weights $w_i$ with $\sum_i w_i=1$,
	and a sub-$\sigma$-algebra $\mathcal G$, Jensen's inequalities are
	\begin{equation*}\tag{P.1}\label{eq:pre-jensen}
		\Phi\left(\sum_i w_i\m v_i\right)\le\sum_i w_i\Phi(\m v_i),
		\qquad
		\Phi\bigl(\mathbb E[\m v\mid\mathcal G]\bigr)
		\le\mathbb E[\Phi(\m v)\mid\mathcal G].
	\end{equation*}
	For square-integrable vectors $\{\m{a}_i\}$ and $\{\m{b}_i\}$, Cauchy--Schwarz inequality gives
	\begin{equation*}\tag{P.2}\label{eq:pre-cs}
		\sum_i w_i\mathbb E|\langle\m a_i,\m b_i\rangle|
		\le
		\left(\sum_i w_i\mathbb E\|\m a_i\|^2\right)^{1/2}
		\left(\sum_i w_i\mathbb E\|\m b_i\|^2\right)^{1/2}.
	\end{equation*}
	Young's inequality, for $\m a, \m b$ and $\eta>0$, gives
	\begin{equation*}\tag{P.3}\label{eq:pre-young}
		2\m a \tr \m b\le\eta \|\m a\|^2+\eta^{-1}\|\m b\|^2,
		\qquad
		\|\m a+\m b\|^2\le(1+\eta)\|\m a\|^2+(1+\eta^{-1})\|\m b\|^2.
	\end{equation*}
	We also use its weighted form, for $a,b>0$, $0<\theta<1$,
	\begin{equation*}\tag{P.4}\label{eq:pre-weighted-young}
		a^\theta b^{1-\theta}\le\theta a+(1-\theta)b.
	\end{equation*}
	
	\section{Original DSG under linear growth}\label{sec:standard-regime}
	We analyze the standard DSG, whose detailed procedure is given in Algorithm \ref{alg:standard-dsgd}, under a linear-growth oracle condition.

    	\begin{algorithm}[!htbp]
		\caption{Decentralized stochastic subgradient method (DSG)}
		\label{alg:standard-dsgd}
		\begin{algorithmic}[1]
			\Require Initial iterates $\m x_i^0\in\R^p$ for $i\in[n]$, weights $\widetilde W_{ij}$,
			\rev{the number of updates $T\ge1$, the modulus $\mu>0$,
				and a shift $\gamma\ge0$.}
			\Ensure Local last iterates $\m x_i^T$ for $i\in[n]$.
			\For{$t=0,\ldots,T-1$}
			\State Set $\alpha^t=2/[\mu(t+1+\gamma)]$.
			\ForAll{nodes $i\in[n]$ in parallel}
			\State Query the oracle at $\m x_i^t$ to obtain
			$\m g_i^t=\m g_i(\m x_i^t,\xi_i^t)$.
			\State Exchange $\m x_i^t$ with neighbors and update
			\begin{equation}\label{eq:standard-dsgd}
				\m x_i^{t+1}=\sum_{j=1}^n\widetilde W_{ij}\m x_j^t
				-\alpha^t\m g_i^t.
			\end{equation}
			\EndFor
			\EndFor
		\end{algorithmic}
	\end{algorithm}
	
	\begin{assum}[Linear-growth oracle]\label{as:linear-oracle}
		For each node $i$, let $\m h_i:\R^p\to\R^p$ be a measurable selection of
		$\partial f_i$. For every $t$, every $i$, and every
		$\mathcal F_t$-measurable query point $\m v$,
		\begin{align}\label{eq:linear-growth}
			\mathbb E[\m g_i(\m v,\xi_i^t)\mid\mathcal F_t]
			&=\m h_i(\m v)\in\partial f_i(\m v),
			\\
			\mathbb E[\|\m g_i(\m v,\xi_i^t)\|^2\mid\mathcal F_t]
			&\le G_0^2+G_1^2\|\m v-\m z^*\|^2
			\quad\text{a.s.},\notag
		\end{align}
		where $G_0,G_1<\infty$ are independent of $t$ and $i$. 
	\end{assum}
    
	\FloatBarrier
	
	The linear-growth condition~\eqref{eq:linear-growth} allows subgradients to grow with distance from the minimizer. In fact, by strong monotonicity, for any $\m h_i^*\in\partial f_i(\m z^*)$,
	$\|\m h_i(\m z)\|\ge\mu\|\m z-\m z^*\|-\|\m h_i^*\|$.
	
	\rev{For the stability estimates, we use the following notations}
    	\begin{equation}\label{eq:DDelta-linear}
		D^t:=\frac1n\mathbb E\|\m x^t-\m 1\otimes\m z^*\|^2,
		\quad
		\Delta^t:=\frac1n\mathbb E\|\m x^t-\m 1\otimes\bar{\m x}^t\|^2.
	\end{equation}
	\begin{equation}\label{eq:linear-constants}
		c_\sigma:=1+\frac{4(1+\sigma)^2}{1-\sigma^2},~
		B_1:=c_\sigma G_1^2,~
		B_0:=c_\sigma G_0^2+\frac{4H_*^2}{1-\sigma^2},~
		C_D:=\max\left\{(1+\gamma)D^0,\frac{2B_0}{\mu^2}\right\}.
	\end{equation}
	
	\begin{proposition}[Stability and consensus]\label{prop:linear-stability}
		Suppose Assumptions~\ref{as:network}--\ref{as:linear-oracle} hold, $D^0<\infty$, and
		\begin{equation}\label{eq:gamma-linear}
			1+\gamma\ge\max\left\{4,\frac{4B_1}{\mu^2}\right\}.
		\end{equation}
		Then the iterates in \eqref{eq:standard-dsgd} satisfy for $t\ge0$,
		\begin{align}
			&D^t\le\frac{C_D}{t+1+\gamma},\label{eq:linear-stability-rates}\\
			&\Delta^t\le C_E(\alpha^t)^2,\label{eq:linear-stability-rates1}
		\end{align}
		\rev{where $C_D$ is given by~\eqref{eq:linear-constants} and $C_E>0$
			is a constant given in proof. If $n=1$, one may take $C_E=0$.}
	\end{proposition}
	
	\begin{proof}
		\rev{Each $\m x_i^t$
			is $\mathcal F_t$-measurable, so~\eqref{eq:linear-growth} gives
			$\mathbb E[\|\m g_i^t\|^2\mid\mathcal F_t]
			\le G_0^2+G_1^2\|\m x_i^t-\m z^*\|^2$. Averaging over the nodes and writing $m^t:=n^{-1}\sum_i\mathbb E\|\m g_i^t\|^2$ yields}
		\begin{equation}\label{eq:linear-moment}
			m^t\overset{\eqref{eq:linear-growth}}{\le} G_0^2+G_1^2D^t.
		\end{equation}
		\textcolor{black}{Decomposing $\m W\m x^t-\m 1\otimes\m z^*=\mathbf1_n\otimes(\bar{\mathbf x}^t-\mathbf z^*)+(\mathbf W-\mathbf M)\mathbf x^t$ and then $
			\mathbf x^t-\mathbf1_n\otimes\mathbf z^*
			=
			\mathbf1_n\otimes(\bar{\mathbf x}^t-\mathbf z^*)
			+(\mathbf I-\mathbf M)\mathbf x^t$, we have}
		\begin{equation}\label{eq:linear-mixing-energy}
			\frac1n\mathbb E\|\m W\m x^t-\m 1\otimes\m z^*\|^2
			=\mathbb E\|\bar{\m x}^t-\m z^*\|^2
			+\frac1n\mathbb E\|(\m W-\m M)\m x^t\|^2
			\overset{\eqref{eq:mixing}}{\le} D^t-(1-\sigma^2)\Delta^t.
		\end{equation}
		\rev{Strong monotonicity gives
			$\langle\m h_i(\m x_i^t)-\m h_i^*,\m x_i^t-\m z^*\rangle
			\ge\mu\|\m x_i^t-\m z^*\|^2$. Averaging this inequality and
			using~\eqref{eq:balanced} yields}
            \begin{equation}\label{eq:linear-descent}
			\begin{aligned}
			&\frac1n\sum_i\mathbb E\langle\m g_i^t,\m x_i^t-\m z^*\rangle
			\overset{\eqref{eq:linear-growth}}{=}
			\frac1n\sum_i\mathbb E
			\langle\m h_i(\m x_i^t),\m x_i^t-\m z^*\rangle\\
			&\ge\mu D^t
			+\frac1n\sum_i\mathbb E
			\langle\m h_i^*,\m x_i^t-\bar{\m x}^t\rangle
			\overset{\eqref{eq:pre-cs}}{\ge}\mu D^t-H_*\sqrt{\Delta^t}.
		\end{aligned}
        \end{equation}
		\textcolor{black}{Writing $\m W-\m I=(\m W-\m M)-(\m I-\m M)$, we use the triangle inequality and~\eqref{eq:mixing} to obtain}
		\begin{equation}\label{eq:mix-current-difference}
			\|(\m W-\m I)\m x^t\|
			\le(1+\sigma)\|(\m I-\m M)\m x^t\|.
		\end{equation}
		\textcolor{black}{Applying Cauchy--Schwarz inequality~\eqref{eq:pre-cs} and \eqref{eq:mix-current-difference} yields}
		\begin{equation}\label{1ng}
			\frac1n\mathbb E
			\left|\langle\m g^t,(\m W-\m I)\m x^t\rangle\right|
			\overset{\eqref{eq:pre-cs}}{\le}\left(\frac1n\mathbb E\|\m g^t\|^2\right)^{1/2}
			\left(\frac1n\mathbb E\|(\m W-\m I)\m x^t\|^2\right)^{1/2}
			\overset{\eqref{eq:mix-current-difference}}{\le}(1+\sigma)\sqrt{m^t\Delta^t}.
		\end{equation}
		\rev{Using Young's inequality \eqref{eq:pre-young} with parameter $(1-\sigma^2)/4$ gives}
		\begin{align}\label{twoineq}
			2\alpha^tH_*\sqrt{\Delta^t}
			&\overset{\eqref{eq:pre-young}}{\le}\frac{1-\sigma^2}{4}\Delta^t
			+\frac{4H_*^2}{1-\sigma^2}(\alpha^t)^2,\\
			2\alpha^t(1+\sigma)\sqrt{m^t\Delta^t}
			&\overset{\eqref{eq:pre-young}}{\le}\frac{1-\sigma^2}{4}\Delta^t
			+\frac{4(1+\sigma)^2}{1-\sigma^2}(\alpha^t)^2m^t.\notag
		\end{align}
		\textcolor{black}{Using~\eqref{eq:standard-dsgd} and $\m W(\m 1\otimes\m z^*)=\m 1\otimes\m z^*$, we expand $D^{t+1}$ as defined in~\eqref{eq:DDelta-linear}. }
		\begin{align}\label{eq:linear-D-recursion}
				D^{t+1}
				={}&\frac1n\mathbb E\|\m W\m x^t-\m 1\otimes\m z^*\|^2
				-\frac{2\alpha^t}{n}\sum_i
				\mathbb E\langle\m g_i^t,\m x_i^t-\m z^*\rangle
-\frac{2\alpha^t}{n}\mathbb E\langle\m g^t,(\m W-\m I)\m x^t\rangle
				+(\alpha^t)^2m^t\\
				\le{}&(1-2\mu\alpha^t)D^t-(1-\sigma^2)\Delta^t
				+2\alpha^t\sqrt{\Delta^t}\bigl(H_*+(1+\sigma)\sqrt{m^t}\bigr)
				+(\alpha^t)^2m^t\notag\\
				\le{}&\bigl(1-2\mu\alpha^t+B_1(\alpha^t)^2\bigr)D^t
				+B_0(\alpha^t)^2-\frac{1-\sigma^2}{2}\Delta^t\notag\\
				\le{}&\bigl(1-2\mu\alpha^t+B_1(\alpha^t)^2\bigr)D^t
				+B_0(\alpha^t)^2,\notag
		\end{align}
		where the first inequality uses~\eqref{eq:linear-mixing-energy}, \eqref{eq:linear-descent}, and~\eqref{1ng}; the second uses~\eqref{eq:linear-moment} and~\eqref{twoineq}; and constants $B_0, B_1$ are given in \eqref{eq:linear-constants}.
		
		We prove \eqref{eq:linear-stability-rates} by induction.
		It holds at $t=0$ because $C_D\ge(1+\gamma)D^0$.
		By~\eqref{eq:gamma-linear}, the coefficient of $D^t$ in
		\eqref{eq:linear-D-recursion} is nonnegative. If
		$D^t\le C_D/(t+1+\gamma)$, then
		\begin{align*}
			D^{t+1}
			&\overset{\eqref{eq:linear-D-recursion}}{\le}\left(1-\frac4{t+1+\gamma}
			+\frac{4B_1}{\mu^2(t+1+\gamma)^2}\right)\frac{C_D}{t+1+\gamma}
			+\frac{4B_0}{\mu^2(t+1+\gamma)^2}\\
			&\overset{\eqref{eq:gamma-linear}}{\le}\left(1-\frac3{t+1+\gamma}\right)\frac{C_D}{t+1+\gamma}
			+\frac{4B_0}{\mu^2(t+1+\gamma)^2}\\
			&\le\frac{C_D}{t+1+\gamma}-\frac{C_D}{(t+1+\gamma)^2}
			\le\frac{C_D}{t+2+\gamma},
		\end{align*}
		\rev{where the last inequality uses $C_D\ge2B_0/\mu^2$. This proves~\eqref{eq:linear-stability-rates}.}
		
		\rev{Combining \eqref{eq:linear-stability-rates} and~\eqref{eq:linear-moment} gives the uniform
			second-moment bound}
		\begin{equation}\label{eq:Gbar-linear}
			m^t\le\bar G^2
			:=G_0^2+\frac{G_1^2C_D}{1+\gamma}.
		\end{equation}
		\rev{Projecting~\eqref{eq:standard-dsgd} onto the disagreement subspace
			gives $(\m I-\m M)\m x^{t+1}=(\m W-\m M)\m x^t
			-\alpha^t(\m I-\m M)\m g^t$. For $\sigma>0$, Young's
			inequality~\eqref{eq:pre-young} with $\eta=(1-\sigma^2)/(2\sigma^2)$
			gives the consensus recursion}
		\begin{equation}\label{eq:linear-consensus-recursion}
			\Delta^{t+1}
			\overset{\eqref{eq:pre-young}}{\le}\rho\Delta^t+c_W\bar G^2(\alpha^t)^2,
			\quad
			\rho:=\frac{1+\sigma^2}{2},
			\quad
			c_W:=\frac{1+\sigma^2}{1-\sigma^2}.
		\end{equation}
		For $\sigma=0$,~\eqref{eq:linear-consensus-recursion} follows because $(\m W-\m M)\m x^t=\m 0$, and one may take $\rho=1/2$.
		
		Unrolling \eqref{eq:linear-consensus-recursion} gives
		\begin{equation}\label{eq:linear-consensus-recursion1}
			\Delta^t
			\le\rho^t\Delta^0
			+c_W\bar G^2\sum_{k=0}^{t-1}
			\rho^{t-1-k}(\alpha^k)^2.
		\end{equation}
		\rev{For $0\le k\le t$, the stepsize ratio satisfies
			$\alpha^k/\alpha^t=(t+1+\gamma)/(k+1+\gamma)
			=1+(t-k)/(k+1+\gamma)\le1+t-k$. Set $u_\rho:=\max\{0,2/\ln(1/\rho)-(1+\gamma)\}$,
			$R_\rho:=\max_{k\in\{\lfloor u_\rho\rfloor,\lceil u_\rho\rceil\}}
			\rho^k(1+k/(1+\gamma))^2$, and $S_\rho:=(4-3\rho+\rho^2)/(1-\rho)^3$.
			\textcolor{black}{Dividing \eqref{eq:linear-consensus-recursion1} by $(\alpha^t)^2$ and using the stepsize ratio gives}}
		\begin{equation*}
			\frac{\Delta^t}{(\alpha^t)^2}
			\overset{\eqref{eq:linear-consensus-recursion1}}{\le}\frac{\Delta^0}{(\alpha^0)^2}
			\rho^t\left(\frac{t+1+\gamma}{1+\gamma}\right)^2
			+c_W\bar G^2\sum_{\ell=0}^{t-1}\rho^\ell(\ell+2)^2
			\le\frac{\Delta^0}{(\alpha^0)^2}R_\rho
			+c_W\bar G^2S_\rho.
		\end{equation*}
		Indeed, let $\phi(u):=\rho^u(1+u/(1+\gamma))^2$ for $u\ge0$.
		Then
		\begin{equation*}
			\frac{\phi'(u)}{\phi(u)}
			=\ln\rho+\frac{2}{1+\gamma+u}
			\begin{cases}
				>0, & 0\le u<u_\rho,\\
				<0, & u>u_\rho.
			\end{cases}
		\end{equation*}
		Consequently, $\max_{u\ge0}\phi(u)=\phi(u_\rho),~
		\max_{k\in\mathbb Z_{\ge0}}\phi(k)
		=
		\max\bigl\{
		\phi(\lfloor u_\rho\rfloor),
		\phi(\lceil u_\rho\rceil)
		\bigr\}
		=R_\rho$. Also, $\sum_{\ell=0}^{\infty}\rho^\ell(\ell+2)^2=S_\rho$.
		\rev{Taking $C_E:=\Delta^0 R_\rho/(\alpha^0)^2+c_W\bar G^2 S_\rho$
			proves~\eqref{eq:linear-stability-rates1}.
			When $n=1$, $\Delta^t=0$ identically.}
	\end{proof}
	
	\rev{For the last-iterate argument, fix an iteration $t_0\ge0$
		and an $\mathcal F_{t_0}$-measurable reference point $\m u$ with
		$\mathbb E\|\m u-\m z^*\|^2<\infty$. The corresponding squared-distance
		quantity is}
	\begin{equation}\label{eq:reference-energy}
		V^t(\m u):=\frac1n\mathbb E
		\|\m x^t-\m 1\otimes\m u\|^2,
		\qquad t\ge t_0.
	\end{equation}
	
	\begin{lemma}[One-step bound]\label{lem:linear-onestep}
		Under the conditions of Proposition~\ref{prop:linear-stability},
		fix $t_0\ge0$ and an $\mathcal F_{t_0}$-measurable reference
		$\m u$ satisfying $\mathbb E\|\m u-\m z^*\|^2<\infty$.
		Then, for every $t\ge t_0$,
		\begin{equation}\label{eq:linear-onestep}
			\alpha^t\mathbb E[F(\bar{\m x}^t)-F(\m u)]
			\le\frac12\bigl(V^t(\m u)-V^{t+1}(\m u)\bigr)
			+K_L(\alpha^t)^2,
		\end{equation}
		where one may take
		\begin{equation}\label{eq:KL}
			K_L:=\frac32C_E+2\bar G^2.
		\end{equation}
	\end{lemma}
	
	\begin{proof}
		\textcolor{black}{Use the update~\eqref{eq:standard-dsgd} to expand $V^{t+1}(\m u)$ from~\eqref{eq:reference-energy}. Since $\m W(\m 1\otimes\m u)=\m 1\otimes\m u$ and $\|\m W\|_2\le1$,}
		\begin{equation}\label{V_v}
			V^{t+1}(\m u)
			\overset{\eqref{eq:standard-dsgd}}{\le}V^t(\m u)
			-\frac{2\alpha^t}{n}\sum_i\mathbb E\langle\m g_i^t,\m x_i^t-\m u\rangle
			-\frac{2\alpha^t}{n}
			\mathbb E\langle\m g^t,(\m W-\m I)\m x^t\rangle+(\alpha^t)^2m^t.
		\end{equation}
		Since $\m x_i^t-\m u$ is $\mathcal F_t$-measurable,
		\begin{equation}\label{inn_bound1}
			\frac{2\alpha^t}{n}\sum_i\mathbb E[\langle\m g_i^t,\m x_i^t-\m u\rangle
			\mid\mathcal F_t]
			\overset{\eqref{eq:linear-growth}}{=}\frac{2\alpha^t}{n}\sum_i\langle\m h_i(\m x_i^t),\m x_i^t-\m u\rangle
			\overset{\eqref{eq:strong-convexity}}{\ge} \frac{2\alpha^t}{n}\sum_i (f_i(\m x_i^t)-f_i(\m u)).
		\end{equation}
		{\color{black}Using~\eqref{1ng}, \eqref{eq:Gbar-linear}, and $1+\sigma\le2$ gives
		\begin{equation}\label{inn_bound2}
			\frac{\alpha^t}{n}\mathbb E\big|\langle\m g^t,(\m W-\m I)\m x^t\rangle\big|
			\le 2\alpha^t\bar G\sqrt{\Delta^t}
			\overset{\eqref{eq:pre-young}}{\le} \Delta^t+\bar G^2(\alpha^t)^2.
		\end{equation}
		Combining this estimate with~\eqref{V_v}, \eqref{inn_bound1},
		and \eqref{eq:Gbar-linear} yields}
		\begin{equation}\label{eq:linear-local-onestep}
			\alpha^t\mathbb E\left[
			\frac1n\sum_i(f_i(\m x_i^t)-f_i(\m u))\right]
			{\le}\frac12\bigl(V^t(\m u)-V^{t+1}(\m u)\bigr)
			+\Delta^t+\frac32\bar G^2(\alpha^t)^2.
		\end{equation}
		By~\eqref{eq:linear-growth}, \eqref{eq:pre-jensen}, and~\eqref{eq:linear-stability-rates}, we have
		\begin{equation}\label{h_bound}
			\frac{1}{n}\sum_i\mathbb E
			\|\m h_i(\bar{\m x}^t)\|^2 \le\bar G^2.
		\end{equation}
		\textcolor{black}{Further, we derive }
		{\revisioncolor
			\begin{align*}
				\alpha^t\mathbb E[F(\bar{\m x}^t)-F(\m u)]
				&\overset{\eqref{eq:strong-convexity}}{\le}\frac{\alpha^t}{n}\sum_i\mathbb E[f_i(\m x_i^t)-f_i(\m u)]
				-\frac{\alpha^t}{n}\sum_i\mathbb E
				\langle\m h_i(\bar{\m x}^t),\m x_i^t-\bar{\m x}^t\rangle\\
				&\le\frac12\bigl(V^t(\m u)-V^{t+1}(\m u)\bigr)
				+\Delta^t+\frac32\bar G^2(\alpha^t)^2+\alpha^t\bar G\sqrt{\Delta^t}\\
				&\overset{\eqref{eq:pre-young}}{\le}\frac12\bigl(V^t(\m u)-V^{t+1}(\m u)\bigr)
				+\frac32\Delta^t+2\bar G^2(\alpha^t)^2,
		\end{align*}}
		\rev{where the second inequality uses \eqref{eq:linear-local-onestep}, Cauchy--Schwarz inequality, and \eqref{h_bound}.
			Using \eqref{eq:linear-stability-rates1} and the definition of $K_L$
			gives~\eqref{eq:linear-onestep}.}
	\end{proof}
	
	\begin{theorem}[Last-iterate objective bound under linear growth]\label{thm:linear-last}
		\rev{Under Assumptions~\ref{as:network}--\ref{as:linear-oracle},
			if $D^0<\infty$ and $\gamma$ satisfies~\eqref{eq:gamma-linear},
			then the following bound holds for every $T\ge1$ and node $i$.}
		\begin{equation}\label{eq:linear-last-rate}
			\mathbb E[F(\m x_i^T)]-F^*
			\le C_{\rm L}
			\frac{1+\ln(T+1+\gamma)}{T+1+\gamma},
		\end{equation}
		where one may take $C_{\rm L}:=A_{\rm L}+2S_{\rm L}+L_{\rm L}$ with
		{\revisioncolor
			\begin{equation*}
				A_{\rm L}:=(1+\gamma)\left(\frac{\mu C_D}{2}+\frac{2K_L}{\mu}\right),
				\quad  S_{\rm L}:=\frac{C_E}{\mu}+\mu C_D+\frac{2K_L}{\mu},\quad 
				L_{\rm L}:=\frac{2}{\mu}\sqrt{nC_E
					\left(G_0^2+\frac{nG_1^2C_D}{1+\gamma}\right)}.
		\end{equation*}}
		Here $C_D,C_E$ are given in Proposition~\ref{prop:linear-stability} and
		$K_L$ in~\eqref{eq:KL}.
	\end{theorem}
	
	\begin{proof}
		\rev{Denote
			$q^t:=\mathbb E[F(\bar{\m x}^t)]-F^*$ and $a_t:=1/(2\alpha^t)=\mu(t+1+\gamma)/4$.
			\textcolor{black}{By dividing \eqref{eq:linear-onestep} with $\m u=\m z^*$ by $\alpha^t$, summing from $t=0$ to $T$, and using $a_t-a_{t-1}=\mu/4$, we obtain}}
		\begin{align}
			\sum_{t=0}^Tq^t
			&\overset{\eqref{eq:linear-onestep}}{\le}\sum_{t=0}^Ta_t(D^t-D^{t+1})+K_L\sum_{t=0}^T\alpha^t\notag\\
			&=a_0D^0+\sum_{t=1}^T(a_t-a_{t-1})D^t
			-a_TD^{T+1}+K_L\sum_{t=0}^T\alpha^t\notag\\
			&\le\frac\mu4(1+\gamma)D^0+\frac\mu4\sum_{t=1}^TD^t
			+\frac{2K_L}{\mu}\sum_{t=0}^T\frac1{t+1+\gamma}\notag\\
			&\overset{\eqref{eq:linear-stability-rates}}{\le}\left(\frac{\mu C_D}{2}+\frac{2K_L}{\mu}\right)
			\bigl(1+\ln(T+1+\gamma)\bigr).\notag\\
			\intertext{\textcolor{black}{Dividing by $T+1$ and using $(T+1+\gamma)/(T+1)\le1+\gamma$, we obtain}}
			\frac1{T+1}\sum_{t=0}^Tq^t
			&\le(1+\gamma)\left(\frac{\mu C_D}{2}+\frac{2K_L}{\mu}\right)
			\frac{1+\ln(T+1+\gamma)}{T+1+\gamma}.\label{eq:linear-average-term}
		\end{align}
		\textcolor{black}{For each $j\in\{1,\ldots,T\}$, we set $r:=T-j$ and use the $\mathcal F_r$-measurable reference $\m u=\bar{\m x}^r$ in~\eqref{eq:linear-onestep}. Applying~\eqref{eq:pre-young} with $\eta=1$ and Jensen's inequality~\eqref{eq:pre-jensen}, we  have for $t\ge r$ that
			\begin{equation}\label{V_D}
				V^t(\bar{\m x}^r)\le2D^t+2D^r.
			\end{equation} 
			Dividing~\eqref{eq:linear-onestep} with
			$\m u=\bar{\m x}^r$ by $\alpha^t$ and summing
			over $t=r,\ldots,T$, we obtain}
            \begin{equation}\label{eq:linear-suffix}
		\begin{aligned}
			\sum_{t=r}^T(q^t-q^r)
			&\overset{\eqref{eq:linear-onestep}}{\le}{}\sum_{t=r}^Ta_t\bigl(V^t(\bar{\m x}^r)
			-V^{t+1}(\bar{\m x}^r)\bigr)+K_L\sum_{t=r}^T\alpha^t\\
			&=a_rV^r(\bar{\m x}^r)
			+\sum_{t=r+1}^T(a_t-a_{t-1})V^t(\bar{\m x}^r)-a_TV^{T+1}(\bar{\m x}^r)+K_L\sum_{t=r}^T\alpha^t\\
			&\overset{\eqref{eq:DDelta-linear},\eqref{eq:reference-energy}}{\le}{}a_r\Delta^r+\frac\mu4\sum_{t=r+1}^TV^t(\bar{\m x}^r)
			+K_L\sum_{t=r}^T\alpha^t\\
			&\overset{\eqref{V_D},\eqref{eq:linear-stability-rates}}{\le}{}\frac{C_E}{\mu(r+1+\gamma)}
			+\frac{\mu C_D\,j}{r+1+\gamma}+\frac{2K_L(j+1)}{\mu(r+1+\gamma)}\\
			&\le{}S_{\rm L}\frac{j+1}{r+1+\gamma}.
		\end{aligned}
        \end{equation}
		The last inequality uses the definition of $S_{\rm L}$.
		
		For every real sequence $\{q^t\}_{t=0}^T$, telescoping the suffix averages gives
        \begin{equation}\label{eq:last-bridge}
		\begin{aligned}
			q^T
			={}&\frac1{T+1}\sum_{t=0}^Tq^t
			+\sum_{j=1}^{T}\Biggl[\frac1j\sum_{s=T-j+1}^Tq^s-\frac1{j+1}\sum_{s=T-j}^Tq^s\Biggr]\\
			={}&\frac1{T+1}\sum_{t=0}^Tq^t
			+\sum_{j=1}^{T}\frac1{j(j+1)}
			\sum_{s=T-j}^T(q^s-q^{T-j}).
		\end{aligned}
        \end{equation}
		\textcolor{black}{Substituting \eqref{eq:linear-suffix} into \eqref{eq:last-bridge} yields}
        \begin{equation}\label{eq:linear-average-last}
		\begin{aligned}
			q^T
			&~ \le \frac1{T+1}\sum_{t=0}^Tq^t
			+S_{\rm L}\sum_{j=1}^{T}\frac1{j(T+1+\gamma-j)} \\
			&~=\frac1{T+1}\sum_{t=0}^Tq^t
			+\frac{S_{\rm L}}{T+1+\gamma}\sum_{j=1}^{T}
			\left(\frac1j+\frac1{T+1+\gamma-j}\right)\\
			&~\le\frac1{T+1}\sum_{t=0}^Tq^t
			+\frac{2S_{\rm L}\bigl(1+\ln(T+1+\gamma)\bigr)}{T+1+\gamma}.\\
			&~\overset{\eqref{eq:linear-average-term}}{\le} (A_{\rm L}+2S_{\rm L})\frac{1+\ln(T+1+\gamma)}{T+1+\gamma}.
		\end{aligned}
		\end{equation}
		It remains to pass from the network average to node $i$. Since
		$n^{-1}\sum_j\m h_j(\m x_i^T)\in\partial F(\m x_i^T)$,
		\rev{combining Jensen's inequality, \eqref{eq:linear-growth}, and
			$\mathbb E\|\m x_i^T-\m z^*\|^2\le nD^T$ gives
			$\mathbb E\|n^{-1}\sum_j\m h_j(\m x_i^T)\|^2
			\le G_0^2+nG_1^2C_D/(1+\gamma)$ \textcolor{black}{by~\eqref{eq:linear-stability-rates}.
			By~\eqref{eq:linear-stability-rates1},
			$\mathbb E\|\m x_i^T-\bar{\m x}^T\|^2\le n C_E(\alpha^T)^2$.
			Convexity at $\m x_i^T$ and the Cauchy--Schwarz inequality therefore give}}
		{\revisioncolor
			\begin{align*}
				\mathbb E[F(\m x_i^T)-F(\bar{\m x}^T)]
				&\le\mathbb E\left\langle\frac1n\sum_j\m h_j(\m x_i^T),
				\m x_i^T-\bar{\m x}^T\right\rangle\\
				&\le\left(G_0^2+\frac{nG_1^2C_D}{1+\gamma}\right)^{1/2}
				\bigl(\mathbb E\|\m x_i^T-\bar{\m x}^T\|^2\bigr)^{1/2}
				\le\frac{L_{\rm L}}{T+1+\gamma}.
		\end{align*}}
		\rev{Adding this estimate to~\eqref{eq:linear-average-last} and
			using $1+\ln(T+1+\gamma)\ge1$ proves~\eqref{eq:linear-last-rate}.}
	\end{proof}

	Under linear oracle growth, a sufficiently large shift ensures
stability. Under superlinear growth, however, a fixed shift
may not prevent divergence from large initial points.
The following proposition demonstrates this using a quartic
example adapted from \citet{mai2021stability}, even in the
one-node deterministic setting.
	
	\begin{proposition}[Divergence of the standard explicit update]\label{prop:divergence}
		Consider the quartic objective $f(x)=\frac\mu2x^2+\frac14x^4$ and the update
			\begin{align}\label{eq:quartic-update}
				x^{t+1}=x^t-\alpha^t(\mu x^t+(x^t)^3)~\text{with}~\alpha^t=\frac{c}{t+1+\gamma},
			\end{align}
		where $\mu>0$, $c>0$ and $\gamma\ge0$ are fixed. If
		\begin{equation}\label{eq:large-initialization}
			\alpha^0|x^0|^2\ge4,
		\end{equation}
		then $|x^t|\to\infty$. Consequently, no fixed pair $(c,\gamma)$ makes \eqref{eq:quartic-update} globally stable over all initial points.
	\end{proposition}
	
	\begin{proof}
		\rev{With $u_t:=\alpha^t|x^t|^2$, the update~\eqref{eq:quartic-update}
			becomes $x^{t+1}=x^t(1-\mu\alpha^t-u_t)$. If $u_t\ge4$, then
			$|1-\mu\alpha^t-u_t|=u_t+\mu\alpha^t-1\ge u_t/2$.
			The stepsize ratio satisfies
			$\alpha^{t+1}/\alpha^t=(t+1+\gamma)/(t+2+\gamma)\ge1/2$, so
			$u_{t+1}=(\alpha^{t+1}/\alpha^t)u_t|1-\mu\alpha^t-u_t|^2
			\ge u_t^3/8\ge2u_t$.}
		Condition~\eqref{eq:large-initialization} therefore propagates, and $u_t\ge2^t u_0$. Hence $|x^t|^2=u_t/\alpha^t\to\infty$.
	\end{proof}
	
	The objective in \eqref{eq:quartic-update} is infinitely differentiable and
	$\mu$-strongly convex, with a cubic gradient that is not globally Lipschitz.
	
	\section{Residual-tamed DSG under polynomial growth}\label{sec:tamed-regime}
	\subsection{Oracle model and algorithm}\label{sec:tamed-method}
	Proposition~\ref{prop:divergence} shows that a fixed shifted stepsize may fail to stabilize the original DSG
method under superlinear oracle growth.
To address this instability, we introduce a residual-tamed
DSG method for stochastic directions that admit a decomposition
into a known component of at most linear growth and a
potentially faster-growing residual.
The method scales only the residual and retains the known
component to provide the restoring action needed for stability.
We formalize this construction below by imposing strong
monotonicity on the retained component and suitable monotonicity
and moment conditions on the residual.
	
	\begin{assum}[Polynomial growth of residual moments]
		\label{as:polynomial-oracle}
		For each node $i$, let $\mathcal A_i:\R^p\to\R^p$ be a known deterministic
		mapping available at node $i$. There are constants $\mu>0$ and $L_A<\infty$,
		uniform in $i$, such that
		\begin{align}
			\langle\mathcal A_i(\m z)-\mathcal A_i(\m v),
			\m z-\m v\rangle
			&\ge\mu\|\m z-\m v\|^2,
			\label{eq:anchor-strong-monotonicity}\\
			\|\mathcal A_i(\m z)\|
			&\le L_A(1+\|\m z\|).
			\label{eq:anchor-growth}
		\end{align}
		\rev{At each iteration $t$, the direction at node $i$ decomposes as}
		\begin{equation}
			\m g_i(\m z,\xi_i^t)
			=\mathcal A_i(\m z)+\m r_i(\m z,\xi_i^t),
			\label{eq:nonlinear-anchor-decomposition}
		\end{equation}
		\rev{The residual $\m r_i(\cdot,\xi_i^t)$ is almost surely monotone,
			so it satisfies}
		\begin{equation}
			\langle\m r_i(\m z,\xi_i^t)-\m r_i(\m v,\xi_i^t),
			\m z-\m v\rangle\ge0
			\quad\text{for all }\m z,\m v.
			\label{eq:residual-monotonicity}
		\end{equation}
		For each node $i$, let $\m h_i:\R^p\to\R^p$ be a measurable
		selection of $\partial f_i$. For every $t$, $i$, and	$\mathcal F_t$-measurable query point $\m v$,
		\begin{equation}
			\mathbb E[\m g_i(\m v,\xi_i^t)\mid\mathcal F_t]
			=\m h_i(\m v)\in\partial f_i(\m v)
			\quad\text{a.s.}
			\label{eq:unbiased-subgradient}
		\end{equation}
		For some $q>1$ and finite $K_2,K_3$, every
		$\mathcal F_t$-measurable query point $\m v$ satisfies
		\begin{equation}
			\mathbb E[\|\m r_i(\m v,\xi_i^t)\|^r\mid\mathcal F_t]
			\le K_r(1+\|\m v\|^{qr})
			\quad\text{a.s.},\qquad r\in\{2,3\}.
			\label{eq:residual-growth}
		\end{equation}
		There is an even integer $P\ge3q+1$ such that
		\begin{equation}
			\textcolor{black}{\frac1n\sum_i\mathbb E\|\m x_i^0\|^P<\infty.}
			\label{eq:initial-P-moment}
		\end{equation}
	\end{assum}
	
	\begin{remark}
		\label{rem:objective-redundancy}
		In the polynomial regime, the strong-convexity of
		Assumption~\ref{as:objective} follows from the oracle model in Assumption \ref{as:polynomial-oracle}. Indeed,
		taking conditional expectations in \eqref{eq:nonlinear-anchor-decomposition} and using
		\eqref{eq:anchor-strong-monotonicity} and
		\eqref{eq:residual-monotonicity} gives
		\begin{equation}
			\langle\m h_i(\m z)-\m h_i(\m v),\m z-\m v\rangle
			\ge\mu\|\m z-\m v\|^2.
			\label{eq:mean-strong-monotonicity}
		\end{equation}
		Since $\m h_i(\m z)\in\partial f_i(\m z)$, this strongly
		monotone subgradient selection implies that $f_i$ is $\mu$-strongly
		convex. \rev{To see this, we write $\m d=\m v-\m z$ and partition
			the segment at $\m z_j=\m z+(j/N)\m d$ for $j=0,\ldots,N$. Summing
			the subgradient inequalities along the partition and using
			\eqref{eq:mean-strong-monotonicity} gives
			$f_i(\m v)-f_i(\m z)\ge\langle\m h_i(\m z),\m d\rangle
			+[\mu(N-1)/(2N)]\|\m d\|^2$. Letting $N\to\infty$ yields
			strong convexity.}
	\end{remark}
	
	The oracle decomposition arises naturally from the loss
of the form
	$
	\phi_i(\m z,\xi)=R_i(\m z)+\ell_i(\m z,\xi),
	$
	where $R_i$ is differentiable and $\mu$-strongly convex with
	$\|\nabla R_i(\m z)\|\le L_A(1+\|\m z\|)$, and
	$\ell_i(\cdot,\xi)$ is convex, possibly nonsmooth, with subgradients
	satisfying the stated residual moment bounds. Then one may take
	$\mathcal A_i=\nabla R_i$ and
	$\m r_i(\m z,\xi)\in\partial\ell_i(\m z,\xi)$.
	For example,
	$R_i(\m z)=\frac\mu2\|\m z\|^2+
	\tau\sum_{j=1}^p\log\cosh(z_j)$ gives
	$\mathcal A_i(\m z)=\mu\m z+\tau\tanh(\m z)$,
	where $\tanh$ acts componentwise and $\tau\ge0$.
	
	For a stepsize $\alpha>0$ and residual
$\m r_i=\m r_i(\m z,\xi)$, define
$
    \psi(s):=\frac{1+2s}{(1+s)^2},
    \; s\ge0.
$
The modified stochastic direction is
$
    \widetilde{\m g}_i
    =\mathcal A_i(\m z)
    +\psi(\sqrt\alpha\|\m r_i\|)\m r_i.
$
At each iteration, each node forms a weighted average of its
own and its neighbors' iterates, queries the oracle at this
mixed point, and updates using the modified direction.
We use the shifted stepsize
$\alpha^t=a/(t+\tau)$ with $a>0$ and $\tau\ge1$.
The complete procedure is given in
Algorithm~\ref{alg:residual-tamed}.
	
	\begin{algorithm}[!htbp]
		\caption{Residual-tamed decentralized stochastic subgradient method}
		\label{alg:residual-tamed}
		\begin{algorithmic}[1]
			\Require Initial iterates $\m x_i^0\in\R^p$ for $i\in[n]$, weights $\widetilde W_{ij}$,
			\rev{the number of updates $T\ge1$, each node's mapping $\mathcal A_i$,
				a stepsize coefficient $a>0$, and a shift $\tau\ge1$.}
			\Ensure Local last iterates $\m x_i^T$ for $i\in[n]$.
			\For{$t=0,\ldots,T-1$}
			\State Set $\alpha^t=a/(t+\tau)$.
			\ForAll{nodes $i\in[n]$ in parallel}
			\State Exchange $\m x_i^t$ with neighbors and form
			$\m y_i^t=\sum_j\widetilde W_{ij}\m x_j^t$.
			\State Query the oracle at $\m y_i^t$ to obtain
			$\m g_i^t=\m g_i(\m y_i^t,\xi_i^t)$.
			\State Compute $\m r_i^t=\m g_i^t-\mathcal A_i(\m y_i^t)$.
			\State Form $\widetilde{\m g}_i^t
			=\mathcal A_i(\m y_i^t)+\psi(\sqrt{\alpha^t}\|\m r_i^t\|)\m r_i^t$.
			\State Update
			\begin{equation}\label{eq:tamed-algorithm}
				\m x_i^{t+1}=\m y_i^t-\alpha^t\widetilde{\m g}_i^t.
			\end{equation}
			\EndFor
			\EndFor
		\end{algorithmic}
	\end{algorithm}
	\FloatBarrier
	
\begin{figure}[!t]
		\centering
		\includegraphics[width=\linewidth]{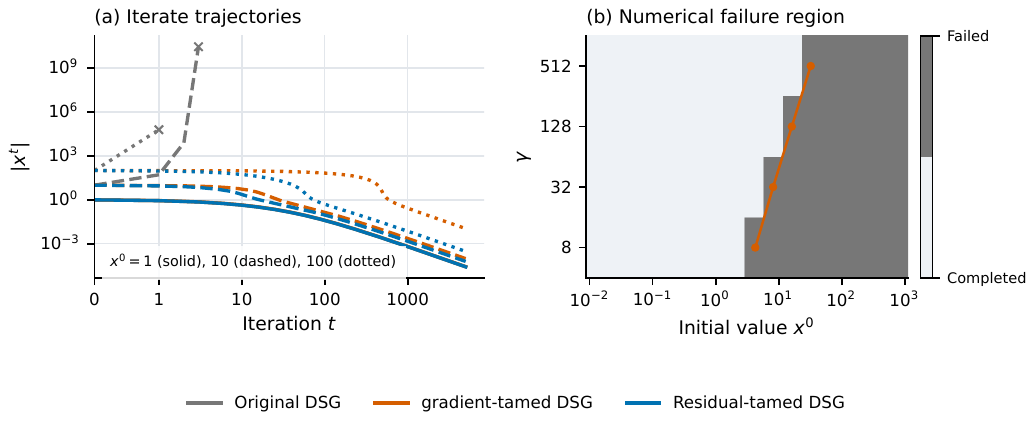}
		\caption{Quartic example $f(x)=x^2/2+x^4/4$ with
    $\alpha^t=2/(t+1+\gamma)$ and $T=5000$.
    (a) Trajectories for $\gamma=32$ and $x^0\in\{1,10,100\}$;
    crosses mark numerical failure.
    (b) Original-DSG failure map over initial values and shifts.
    Dark cells indicate $|x^t|>10^{12}$ or a nonfinite iterate.
    The orange curve marks the sufficient divergence threshold
    $\alpha^0|x^0|^2=4$ from~\eqref{eq:large-initialization}.}
		\label{fig:residual-taming-mechanism}
		\label{fig:exp-stability}
	\end{figure}

	Full-direction taming applies the taming factor to the entire
stochastic direction
$\m g_i=\mathcal A_i(\m z)+\m r_i$, giving
$
    \widetilde{\m g}_{i,\mathrm{full}}
    =\psi(\sqrt\alpha\|\m g_i\|)
    \bigl(\mathcal A_i(\m z)+\m r_i\bigr).
$
When $\|\m g_i\|$ is large, the scaling limits the update size
but also attenuates $\mathcal A_i(\m z)$, weakening its restoring
effect.
Residual-tamed DSG leaves $\mathcal A_i(\m z)$ unchanged
and applies the scaling only to $\m r_i$.
        	Figure~\ref{fig:residual-taming-mechanism} illustrates this
distinction for the quartic example $f(x)=\mu x^2/2+x^4/4$ .
The original DSG method can diverge from large initial points,
whereas both tamed methods avoid numerical failure in the
tested runs.
Residual-tamed DSG approaches the minimizer more rapidly than
full-direction taming from the larger initial points.
	
\begin{figure}[!htbp]
    \centering
    \includegraphics[width=\linewidth]{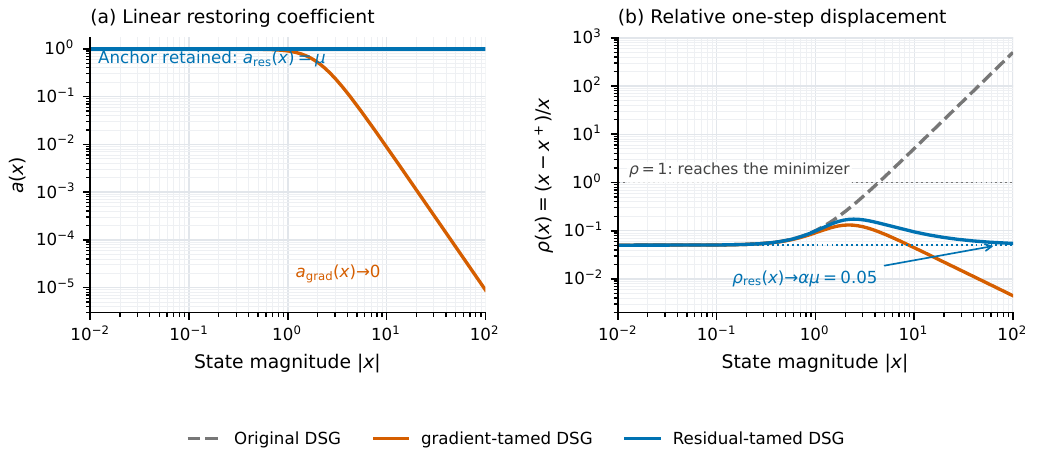}
    \caption{Comparison of one-step updates for the quartic example
        with $\mu=1$ and $\alpha=0.05$.
        (a) Coefficient of the linear component after taming.
        (b) Relative decrease $\rho(x)=(x-x^+)/x$.
        The horizontal lines mark $\rho=1$ and
        $\rho=\alpha\mu=0.05$.}
    \label{fig:anchor-mechanism}
\end{figure}

	Figure~\ref{fig:anchor-mechanism} further compares full-direction and
residual taming for $f(x)=\mu x^2/2+x^4/4$, with
$\mu=1$ and $\alpha=0.05$.
Figure~2(a) shows how the two rules affect the linear component
$\mu x$.
Full-direction taming reduces its coefficient to
$\mu\psi(\sqrt\alpha|\mu x+x^3|)$, which tends to zero as
$|x|\to\infty$.
Residual taming preserves the coefficient $\mu$.
Figure~2(b) shows the relative decrease
$\rho(x):=(x-x^+)/x$, where $x^+$ denotes the next iterate.
The two updates satisfy
\begin{align*}
    \rho_{\rm grad}(x)
    =\alpha\psi(\sqrt\alpha|\mu x+x^3|)(\mu+x^2),\quad 
    \rho_{\rm res}(x)
    =\alpha\bigl(\mu+\psi(\sqrt\alpha|x|^3)x^2\bigr).
\end{align*}
Since $s\psi(s)\to2$ as $s\to\infty$,
\begin{equation*}
    \lim_{|x|\to\infty}\rho_{\rm grad}(x)=0,
    \qquad
    \lim_{|x|\to\infty}\rho_{\rm res}(x)=\alpha\mu=0.05.
\end{equation*}
Thus, far from the minimizer, full-direction taming removes
a vanishing fraction of the distance per step, whereas
residual taming removes approximately $5\%$.
This explains the faster decrease from large initial points
observed in Figure~\ref{fig:residual-taming-mechanism}.

The taming function is designed to damp large residuals while
leaving small residuals nearly unchanged.
Indeed, $\psi(s)$ remains close to $1$ when $s$ is small,
while $s\psi(s)$ is bounded for all $s\ge0$.
For every $\m r$ and $\alpha>0$, these properties give
\begin{align}
    0<\psi(\sqrt\alpha\|\m r\|)&\le1,
   \quad 
    \|\psi(\sqrt\alpha\|\m r\|)\m r\|
    \le\frac{2}{\sqrt\alpha},\quad
    \|[1-\psi(\sqrt\alpha\|\m r\|)]\m r\|
    \le\alpha\|\m r\|^3.  \label{eq:psi-bounds}
\end{align}
To verify these bounds, set $s=\sqrt\alpha\|\m r\|$ and note that
\begin{equation*}
    s\psi(s)=\frac{s(1+2s)}{(1+s)^2}\le2,
    \qquad
    1-\psi(s)=\frac{s^2}{(1+s)^2}\le s^2.
\end{equation*}

\begin{remark}[Other taming functions]
    The analysis also applies when $\psi$ is replaced by a
    measurable function $\vartheta:[0,\infty)\to(0,1]$
    satisfying
    \begin{equation*}
        s\vartheta(s)\le c_0,
        \qquad
        1-\vartheta(s)\le c_1s^2,
        \qquad s\ge0,
    \end{equation*}
    for some constants $c_0,c_1>0$, with corresponding changes
    to the constants in the bounds.
    These conditions limit the size of the scaled residual
    while keeping the scaling factor close to $1$ for small
    arguments.
    For example, $\vartheta(s)=1/\sqrt{1+s^2}$ satisfies
    these conditions with $c_0=1$ and $c_1=1/2$.
\end{remark}

	\subsection{Stability analysis}\label{sec:tamed-stability}
	For $\alpha>0$, define the tamed oracle map
	\begin{equation}\label{eq:tamed-map}
		\widetilde{\m g}_{i,\alpha}(\m z,\xi)
		:=\mathcal A_i(\m z)
		+\psi(\sqrt\alpha\|\m r_i(\m z,\xi)\|)
		\m r_i(\m z,\xi).
	\end{equation}
	
	\begin{lemma}\label{lem:dissipativity}
		\rev{Under Assumption~\ref{as:polynomial-oracle}, let
			\textcolor{black}{$\kappa'_{i,\alpha}(\xi):=\|\mathcal A_i(\m 0)\|
				+\min\{\|\m r_i(\m 0,\xi)\|,2/\sqrt\alpha\}$.}
			Then, for every $\m z\in\R^p$, the following bounds hold almost surely:}
		\begin{align}
			\langle\m z,\widetilde{\m g}_{i,\alpha}(\m z,\xi)\rangle
			&\ge\frac\mu2\|\m z\|^2
			-\textcolor{black}{\frac{\kappa'_{i,\alpha}(\xi)^2}{2\mu}},\label{eq:dissipativity}\\
			\|\widetilde{\m g}_{i,\alpha}(\m z,\xi)\|
			&\le L_A(1+\|\m z\|)+\frac{2}{\sqrt\alpha}.\label{eq:dissipativity1}
		\end{align}
	\end{lemma}
	
	\begin{proof}
		By~\eqref{eq:anchor-strong-monotonicity} and
		\eqref{eq:residual-monotonicity},
		\begin{align}
			\langle\m z,\mathcal A_i(\m z)\rangle
			&\ge\mu\|\m z\|^2-\|\m z\|\|\mathcal A_i(\m 0)\|,\label{anchor_estimate}\\
			\langle\m z,\m r_i(\m z,\xi)\rangle
			&\ge\langle\m z,\m r_i(\m 0,\xi)\rangle
			\ge-\|\m z\|\|\m r_i(\m 0,\xi)\|.\notag
		\end{align}
		{\color{black}Set $s=\sqrt\alpha\|\m r_i(\m z,\xi)\|$.
		Since $0<\psi(s)\le1$ and
		$\|\psi(s)\m r_i(\m z,\xi)\|\le2/\sqrt\alpha$
		by~\eqref{eq:psi-bounds},
		\begin{align*}
			\langle\m z,\psi(s)\m r_i(\m z,\xi)\rangle
			&\ge-\|\m z\|\|\m r_i(\m 0,\xi)\|,\\
			\langle\m z,\psi(s)\m r_i(\m z,\xi)\rangle
			&\ge-\|\m z\|\|\psi(s)\m r_i(\m z,\xi)\|
			\ge-\frac{2\|\m z\|}{\sqrt\alpha}.
		\end{align*}
		Combining these bounds with \eqref{anchor_estimate} gives
		\begin{align*}
			\langle\m z,\widetilde{\m g}_{i,\alpha}(\m z,\xi)\rangle
			\ge\mu\|\m z\|^2-\kappa'_{i,\alpha}(\xi)\|\m z\|
			\overset{\eqref{eq:pre-young}}{\ge}
			\frac\mu2\|\m z\|^2-\frac{\kappa'_{i,\alpha}(\xi)^2}{2\mu}.
		\end{align*}}
		Applying the triangle inequality, \eqref{eq:anchor-growth}, and
		\eqref{eq:psi-bounds} gives
		\begin{equation*}
			\|\widetilde{\m g}_{i,\alpha}(\m z,\xi)\|
			\le\|\mathcal A_i(\m z)\|
			+\|\psi(s)\m r_i(\m z,\xi)\|
			\le L_A(1+\|\m z\|)+\frac2{\sqrt\alpha}.
		\end{equation*}
	\end{proof}
	
	\begin{proposition}[Uniform moment bound for the iterates]\label{prop:high-moment}
		Suppose Assumptions~\ref{as:network} and
		\ref{as:polynomial-oracle} hold, and \textcolor{black}{$0<\alpha^0\le\bar\alpha$, where}
		{\color{black}\begin{equation}\label{eq:moment-stepsize}
			\bar\alpha:=\min\left\{\frac{\mu}{4L_A^2},\frac{1}{4\mu}\right\}.
		\end{equation}
		Then}
		\begin{equation}\label{eq:uniform-P}
			\sup_{t\ge0}\frac1n\sum_i
			\mathbb E\|\m x_i^t\|^P\le C_P<\infty.
		\end{equation}
		Consequently, for $0<r\le P$,
		\begin{align}\label{moment_order}
			\frac1n\sum_i\mathbb E\|\m x_i^t\|^r
			&\le\left(\frac1n\sum_i\mathbb E\|\m x_i^t\|^P\right)^{r/P}
			\le C_P^{r/P},\\
			\mathbb E\|\m x_i^t\|^r
			&\le\bigl(\mathbb E\|\m x_i^t\|^P\bigr)^{r/P}
			\le(nC_P)^{r/P}.\notag
		\end{align}
	\end{proposition}
	
\begin{proof}
    Fix a node $i$ and an iteration $t$, and write
    $\mathbb E_t[\cdot]:=\mathbb E[\cdot\mid\mathcal F_t]$.
    Set $d=L_A\sqrt{\alpha^0}+2$.
    By~\eqref{eq:dissipativity1}, we have 
    $
        \alpha^t\|\widetilde{\m g}_i^t\|
        \le L_A\alpha^t\|\m y_i^t\|+d\sqrt{\alpha^t}.
    $
    Taking squared norms in~\eqref{eq:tamed-algorithm},
    expanding, and using~\eqref{eq:dissipativity} and
    \eqref{eq:dissipativity1}, we obtain
    \begin{align}
        \|\m x_i^{t+1}\|^2
        \le
        \bigl(1-\mu\alpha^t+2L_A^2(\alpha^t)^2\bigr)
        \|\m y_i^t\|^2
        +\frac{\alpha^t}{\mu}
        [\kappa'_{i,\alpha^t}(\xi_i^t)]^2
        +2\alpha^t d^2
        \le(1-\mu\alpha^t/2)\|\m y_i^t\|^2+Z,
        \label{eq:tamed-square-recursion}
    \end{align}
    where $Z:=\alpha^t\left(
        {[\kappa'_{i,\alpha^t}(\xi_i^t)]^2}/{\mu}
        +2d^2\right)$, the second inequality follows from
    $2L_A^2\alpha^t\le\mu/2$ by~\eqref{eq:moment-stepsize}.

    Combining definition of $\kappa'_{i,\alpha^t}$ with
    \eqref{eq:anchor-growth} and~\eqref{eq:residual-growth}
    at $\m{v}=\m{0}$ gives
    \begin{equation*}
        \sqrt{\alpha^t}\,
        \kappa'_{i,\alpha^t}(\xi_i^t)\le d,
        \qquad
        \mathbb E_t[\kappa'_{i,\alpha^t}(\xi_i^t)]^2
        \le2(L_A^2+K_2).
    \end{equation*}
    Consequently,
    \begin{align}
        &0\le Z
        \le C_0:=(\mu^{-1}+2\alpha^0)d^2,\notag\\
        &\mathbb E_t Z
        \le C_1\alpha^t ~\text{with}
        ~ C_1:=2(L_A^2+K_2)/\mu+2d^2.
        \label{eq:tamed-increment-bounds}
    \end{align}
    For every integer $j\ge1$,
    $
        \mathbb E_t Z^j
        \le C_0^{j-1}\mathbb E_t Z
        \le C_0^{j-1}C_1\alpha^t.
    $
    Let $m=P/2$, $\lambda=1-\mu\alpha^t/2\in[0,1]$, and
    $B_P=C_1\sum_{j=1}^{m}\binom{m}{j}C_0^{j-1}$.
    Since $\m y_i^t$ is $\mathcal F_t$-measurable, raising
    \eqref{eq:tamed-square-recursion} to the power $m$
    and taking conditional expectations yields
    \begin{align}
        \mathbb E_t\|\m x_i^{t+1}\|^P
        &\le\lambda^m\|\m y_i^t\|^P
        +\sum_{j=1}^m\binom{m}{j}
        \bigl(\lambda\|\m y_i^t\|^2\bigr)^{m-j}
        \mathbb E_t Z^j\notag\\
        &\le(1-\mu\alpha^t/2)\|\m y_i^t\|^P
        +B_P\alpha^t(1+\|\m y_i^t\|^{P-2}),
        \label{bi_expan}
    \end{align}
    where we used $\lambda^m\le\lambda$ and
    $\|\m y_i^t\|^{2(m-j)}\le1+\|\m y_i^t\|^{P-2}$
    for $1\le j\le m$.
    Apping Young's
    inequality~\eqref{eq:pre-weighted-young} with $\theta=(P-2)/P$ gives
    \begin{equation}\label{B_bound}
        B_P\|\m y_i^t\|^{P-2}
        \le\frac\mu4\|\m y_i^t\|^P
        +B_P(1-\theta)
        (4\theta B_P/\mu)^{\theta/(1-\theta)}.
    \end{equation}
    Combining~\eqref{bi_expan} and~\eqref{B_bound} gives
    \begin{equation}\label{eq:conditional-P}
        \mathbb E_t\|\m x_i^{t+1}\|^P
        \le(1-\mu\alpha^t/4)\|\m y_i^t\|^P
        +b_P\alpha^t,
    \end{equation}
    where
    $b_P:=B_P[1+(1-\theta)
    (4\theta B_P/\mu)^{\theta/(1-\theta)}]$.
    Applying Jensen's inequality~\eqref{eq:pre-jensen} gives
    \begin{equation}\label{eq:moment-mixing}
        \frac1n\sum_i\|\m y_i^t\|^P
        \le\frac1n\sum_i\sum_j
        \widetilde W_{ij}\|\m x_j^t\|^P
        =\frac1n\sum_j\|\m x_j^t\|^P,
    \end{equation}
    where the equality uses $\sum_i\widetilde W_{ij}=1$.
    Denote $M_P^t:=n^{-1}\sum_i\mathbb E\|\m x_i^t\|^P$.
    Taking expectations in~\eqref{eq:conditional-P},
    averaging over $i$, and using~\eqref{eq:moment-mixing},
    we obtain
    \begin{equation}\label{eq:tamed-P-recursion}
        M_P^{t+1}
        \le(1-\mu\alpha^t/4)M_P^t+b_P\alpha^t.
    \end{equation}
    Set
    \begin{equation}\label{eq:moment-constant}
        C_P:=\max\{M_P^0,4b_P/\mu\}.
    \end{equation}
    By~\eqref{eq:initial-P-moment}, $C_P<\infty$.
    If $M_P^t\le C_P$, then~\eqref{eq:tamed-P-recursion}
    implies
    $
        M_P^{t+1}
        \le(1-\mu\alpha^t/4)C_P+b_P\alpha^t
        \le C_P,
    $
    because $0\le\mu\alpha^t/4\le1$ and
    $b_P\le\mu C_P/4$.
    Since $M_P^0\le C_P$, induction
    proves~\eqref{eq:uniform-P}.
    For $0<r\le P$, employing Lyapunov's and Jensen's inequalities
    yields~\eqref{moment_order}.
\end{proof}

	Define the taming error by
	\begin{equation}\label{eq:taming-bias}
		\m b_i^t:=\m g_i^t-\widetilde{\m g}_i^t
		=[1-\psi(\sqrt{\alpha^t}\|\m r_i^t\|)]\m r_i^t.
	\end{equation}
The conditional bias of the tamed oracle is $\mathbb E[\widetilde{\m g}_i^t]
    -\m h_i(\m y_i^t)
    =-\mathbb E[\m b_i^t]$.
	
	\begin{lemma}[Second-moment and taming-error bounds]\label{lem:tamed-bias}
		Under the conditions of Proposition~\ref{prop:high-moment}, let
		$U_P:=C_P^{1/P}$ and $U_*:=\max\{U_P,\|\m z^*\|\}$, where $C_P$
		is given by~\eqref{eq:moment-constant}. One may take
		\begin{equation}\label{eq:tamed-moment-constants}		H^2:=2L_A^2(1+U_P)^2+2K_2(1+U_P^{2q}),\quad G_2:=2H^2, \quad
			B:=K_3(1+U_P^{3q})(U_P+U_*).
		\end{equation}
		These constants are independent of $t$ and satisfy
		\begin{equation}\label{eq:tamed-second-moment}
			\frac1n\sum_i\mathbb E
			\bigl[\|\m g_i^t\|^2+\|\widetilde{\m g}_i^t\|^2\bigr]
			\le G_2, \quad
			\frac1n\sum_i\mathbb E
			\left|\langle\m b_i^t,\m y_i^t-\m u\rangle\right|
			\le B\alpha^t,
		\end{equation}
		where $\m u=\m z^*$ or $\m u=\bar{\m x}^s$ for any $s\le t$.
		\rev{The selected subgradients at local iterates, mixed points and
			network averages have uniformly bounded second moments. In particular,
			$\sup_{t\ge0}n^{-1}\sum_i\mathbb E\|\m h_i(\bar{\m x}^t)\|^2\le H^2$.}
		For each fixed node $i$, one may also take
		\begin{equation}\label{eq:tamed-local-subgradient-constant}
			\sup_{t\ge0}\mathbb E\left\|
			\frac1n\sum_j\m h_j(\m x_i^t)\right\|^2
			\le H_{\rm loc}^2
			:=2L_A^2\bigl(1+(nC_P)^{1/P}\bigr)^2
			+2K_2\bigl(1+(nC_P)^{2q/P}\bigr).
		\end{equation}
	\end{lemma}
	
	\begin{proof}
		For either $\m d_i^t=\m g_i^t$ or $\m d_i^t=\widetilde{\m g}_i^t$,
		\eqref{eq:psi-bounds}, \eqref{eq:anchor-growth}, and
		\eqref{eq:residual-growth} give
		\begin{equation}\label{eq:tamed-direction-conditional-moment}
			\mathbb E[\|\m d_i^t\|^2\mid\mathcal F_t]
			\le2L_A^2(1+\|\m y_i^t\|)^2
			+2K_2(1+\|\m y_i^t\|^{2q}).
		\end{equation}
		Taking expectations in~\eqref{eq:tamed-direction-conditional-moment}
		and averaging over $i$, we obtain
		\begin{align*}
			\frac1n\sum_i\mathbb E\|\m d_i^t\|^2
			&\le2L_A^2\left(1+
			\left(\frac1n\sum_i\mathbb E\|\m y_i^t\|^2\right)^{1/2}\right)^2
			+2K_2\left(1+\frac1n\sum_i\mathbb E\|\m y_i^t\|^{2q}\right)\\
			&\le2L_A^2(1+U_P)^2+2K_2(1+U_P^{2q})=H^2,
		\end{align*}
		where the second inequality uses~\eqref{eq:moment-mixing},
		\eqref{eq:uniform-P}, and $2q\le P$.
		Since $G_2=2H^2$, this proves the first bound in~\eqref{eq:tamed-second-moment}.
		
		By~\eqref{eq:taming-bias}, \eqref{eq:psi-bounds}, and
		\eqref{eq:residual-growth},
		\begin{equation}\label{eq:tamed-bias-conditional-moment}
			\mathbb E[\|\m b_i^t\|\mid\mathcal F_t]
			\le\alpha^t\mathbb E[\|\m r_i^t\|^3\mid\mathcal F_t]
			\le\alpha^tK_3(1+\|\m y_i^t\|^{3q}).
		\end{equation}
		Set $m:=3q+1\le P$. Combining~\eqref{eq:moment-mixing},
		\eqref{eq:uniform-P}, and~\eqref{eq:pre-jensen} gives
		\begin{equation}\label{eq:tamed-reference-moments}
			\frac1n\sum_i\mathbb E\|\m y_i^t\|^m\le U_P^m,
			\qquad
			\mathbb E\|\m u\|^m\le U_*^m.
		\end{equation}
		Applying H\"older's inequality with exponents $m/(3q)$ and $m$ yields
		\begin{equation}\label{eq:tamed-mixed-reference-moment}
			\frac1n\sum_i\mathbb E[\|\m y_i^t\|^{3q}\|\m u\|]
			\le\left(\frac1n\sum_i\mathbb E\|\m y_i^t\|^m\right)^{3q/m}
			\bigl(\mathbb E\|\m u\|^m\bigr)^{1/m}
			\le U_P^{3q}U_*.
		\end{equation}
		Since $\m y_i^t-\m u$ is $\mathcal F_t$-measurable,
		\begin{align*}
			\frac1n\sum_i\mathbb E|\langle\m b_i^t,\m y_i^t-\m u\rangle|
			&\le\frac1n\sum_i\mathbb E\left[
			\mathbb E[\|\m b_i^t\|\mid\mathcal F_t]\,
			\|\m y_i^t-\m u\|\right]\\
			&\overset{\eqref{eq:tamed-bias-conditional-moment}}{\le}
			\frac{\alpha^tK_3}{n}\sum_i
			\mathbb E\bigl[(1+\|\m y_i^t\|^{3q})(\|\m y_i^t\|+\|\m u\|)\bigr]\\
			&\le\alpha^tK_3(U_P+U_*+U_P^{3q+1}+U_P^{3q}U_*)
			=B\alpha^t,
		\end{align*}
		where the last inequality uses~\eqref{eq:tamed-reference-moments}
		and~\eqref{eq:tamed-mixed-reference-moment}.
		This proves the second bound in~\eqref{eq:tamed-second-moment}.
		
		For any $\mathcal F_t$-measurable query point $\m v$,
		\begin{align}\label{eq:selected-subgradient-growth}
			\|\m h_i(\m v)\|^2
			&\overset{\eqref{eq:unbiased-subgradient},\,\eqref{eq:pre-jensen}}{\le}
			\mathbb E[\|\m g_i(\m v,\xi_i^t)\|^2\mid\mathcal F_t]\\
			&\overset{\eqref{eq:anchor-growth},\,\eqref{eq:residual-growth}}{\le}
			2L_A^2(1+\|\m v\|)^2+2K_2(1+\|\m v\|^{2q})
			\quad\text{a.s.}\notag
		\end{align}
		Substituting $\m v=\m x_i^t$, $\m y_i^t$, and $\bar{\m x}^t$
		into~\eqref{eq:selected-subgradient-growth} and using
		\eqref{eq:moment-mixing}, \eqref{eq:uniform-P}, and
		\eqref{eq:pre-jensen} gives 
		\begin{equation}\label{eq:tamed-average-subgradient-moment}
			\frac1n\sum_i\mathbb E\|\m h_i({\m v})\|^2\le H^2, \quad \m v \in \{\m x_i^t, \m y_i^t, \bar{\m x}^t\}
		\end{equation}
		For a fixed node $i$, applying~\eqref{eq:pre-jensen} yields
		\begin{align*}
			\mathbb E\left\|\frac1n\sum_j\m h_j(\m x_i^t)\right\|^2
			\le\frac1n\sum_j\mathbb E\|\m h_j(\m x_i^t)\|^2
			\le2L_A^2\bigl(1+(nC_P)^{1/P}\bigr)^2
			+2K_2\bigl(1+(nC_P)^{2q/P}\bigr)=H_{\rm loc}^2,
		\end{align*}
		where the second inequality uses~\eqref{eq:selected-subgradient-growth}
		and $\mathbb E\|\m x_i^t\|^P\le nC_P$.
		This proves~\eqref{eq:tamed-local-subgradient-constant}.
	\end{proof}
	
	\rev{In addition to $D^t$ and $\Delta^t$ in~\eqref{eq:DDelta-linear},
		we use the following notations: $Y^t:=n^{-1}\mathbb E\|\m y^t-\m 1\otimes\m z^*\|^2$ and
		$\Delta_y^t:=n^{-1}\mathbb E\|\m y^t-\m 1\otimes\bar{\m x}^t\|^2$.}
	Assumption~\ref{as:network} implies
	\begin{equation}\label{eq:mixed-bounds}
		Y^t\le D^t-(1-\sigma^2)\Delta^t,
		\qquad
		\Delta_y^t\le\sigma^2\Delta^t.
	\end{equation}
	
	\begin{proposition}[Stability and consensus]\label{prop:tamed-stability}
		\rev{Suppose Assumptions~\ref{as:network} and
			\ref{as:polynomial-oracle} hold, \textcolor{black}{$2\mu a>1$, and}
			{\color{black}\begin{equation}\label{eq:tamed-shift}
				\tau\ge\tau_0:=\max\left\{1,4\mu a,\frac{4aL_A^2}{\mu}\right\}.
			\end{equation}
			Then, for every $t\ge0$,}}
		\begin{align}
			&D^t\le\frac{\widetilde C_D}{t+\tau},\label{eq:tamed-stability-rates}\\
			&\Delta^t\le\widetilde C_E(\alpha^t)^2,\label{eq:tamed-stability-rates1}
		\end{align}
		\rev{for finite constants $\widetilde C_D$ and $\widetilde C_E$.}
	\end{proposition}
	
	\begin{proof}
		\textcolor{black}{Applying the condition~\eqref{eq:tamed-shift} and the
		definition of $\bar\alpha$ in~\eqref{eq:moment-stepsize} implies}
		\begin{equation}\label{eq:tamed-stepsize-bounds}
			\alpha^t\le\alpha^0=\frac a\tau\le\textcolor{black}{\bar\alpha},
			\qquad
			0\le2\mu\alpha^t\le\frac12,
			\qquad t\ge0.
		\end{equation}
		By Remark~\ref{rem:objective-redundancy}, each $f_i$ is $\mu$-strongly convex.
		Applying~\eqref{eq:strong-convexity} with $\m z=\m y_i^t$
		and $\m v=\m z^*$ gives
		\begin{equation}\label{eq:first-strong-convexity-tamed}
			\langle\m h_i(\m y_i^t),\m y_i^t-\m z^*\rangle
			\ge f_i(\m y_i^t)-f_i(\m z^*)
			+\frac\mu2\|\m y_i^t-\m z^*\|^2.
		\end{equation}
		Applying~\eqref{eq:strong-convexity} with $\m z=\bar{\m x}^t$
		and $\m v=\m y_i^t$ yields
		\begin{equation}\label{eq:second-strong-convexity-tamed}
			f_i(\m y_i^t)
			\ge f_i(\bar{\m x}^t)
			+\langle\m h_i(\bar{\m x}^t),\m y_i^t-\bar{\m x}^t\rangle
			+\frac\mu2\|\m y_i^t-\bar{\m x}^t\|^2.
		\end{equation}
		Since $\bar{\m y}^t=\bar{\m x}^t$, the orthogonal decomposition
		$\m y^t-\m1\otimes\m z^*
		=\m1\otimes(\bar{\m x}^t-\m z^*)
		+(\m y^t-\m1\otimes\bar{\m x}^t)$ gives
		\begin{equation}\label{eq:tamed-mean-gap}
			\mathbb E[F(\bar{\m x}^t)-F^*]
			\ge\frac\mu2\mathbb E\|\bar{\m x}^t-\m z^*\|^2
			=\frac\mu2(Y^t-\Delta_y^t).
		\end{equation}
		Substituting~\eqref{eq:second-strong-convexity-tamed} into
		\eqref{eq:first-strong-convexity-tamed}, taking expectations,
		and averaging over $i$, we obtain
        \begin{equation}\label{eq:tamed-mean-descent}
		\begin{aligned}
			\frac1n\sum_i\mathbb E\langle\m h_i(\m y_i^t),\m y_i^t-\m z^*\rangle
			&\ge\mathbb E[F(\bar{\m x}^t)-F^*]
			+\frac\mu2(Y^t+\Delta_y^t)+\frac1n\sum_i\mathbb E
			\langle\m h_i(\bar{\m x}^t),\m y_i^t-\bar{\m x}^t\rangle\\
			&\overset{\eqref{eq:tamed-mean-gap}}{\ge}
			\mu Y^t+\frac1n\sum_i\mathbb E
			\langle\m h_i(\bar{\m x}^t),\m y_i^t-\bar{\m x}^t\rangle
			\ge\mu Y^t-H\sqrt{\Delta_y^t},
		\end{aligned}
        \end{equation}
		where the last inequality uses Cauchy--Schwarz inequality~\eqref{eq:pre-cs}
		and~\eqref{eq:tamed-average-subgradient-moment}.
		Since $\m y_i^t-\m z^*$ is $\mathcal F_t$-measurable,
		\begin{align}\label{eq:tamed-stochastic-descent}
			\frac1n\sum_i\mathbb E\langle\m g_i^t,\m y_i^t-\m z^*\rangle
			\overset{\eqref{eq:unbiased-subgradient}}{=}
			\frac1n\sum_i\mathbb E\langle\m h_i(\m y_i^t),\m y_i^t-\m z^*\rangle
			\overset{\eqref{eq:tamed-mean-descent}}{\ge}
			\mu Y^t-H\sqrt{\Delta_y^t}.
		\end{align}
		Applying Young's inequality~\eqref{eq:pre-young} yields
		\begin{equation}\label{eq:tamed-consensus-young}
			2H\sigma\alpha^t\sqrt{\Delta^t}
			\le\frac{1-\sigma^2}{2}\Delta^t
			+\frac{2H^2\sigma^2}{1-\sigma^2}(\alpha^t)^2.
		\end{equation}
		Using~\eqref{eq:tamed-algorithm} and~\eqref{eq:taming-bias},
		we expand $D^{t+1}$ as defined in~\eqref{eq:DDelta-linear}:
        \begin{equation}\label{eq:tamed-D-recursion}
		\begin{aligned}
			D^{t+1}
			={}&Y^t-\frac{2\alpha^t}{n}\sum_i
			\mathbb E\langle\m g_i^t,\m y_i^t-\m z^*\rangle
			+\frac{2\alpha^t}{n}\sum_i
			\mathbb E\langle\m b_i^t,\m y_i^t-\m z^*\rangle
			+\frac{(\alpha^t)^2}{n}\sum_i\mathbb E\|\widetilde{\m g}_i^t\|^2\\
			\le{}&(1-2\mu\alpha^t)Y^t
			+2H\alpha^t\sqrt{\Delta_y^t}+(2B+G_2)(\alpha^t)^2\\
			\le{}&(1-2\mu\alpha^t)D^t-\frac{1-\sigma^2}{2}\Delta^t
			+2H\sigma\alpha^t\sqrt{\Delta^t}+(2B+G_2)(\alpha^t)^2\\
			\le{}&(1-2\mu\alpha^t)D^t
			+\left(2B+G_2+\frac{2H^2\sigma^2}{1-\sigma^2}\right)(\alpha^t)^2,
		\end{aligned}
        \end{equation}
		where the first inequality uses~\eqref{eq:tamed-stochastic-descent}
		and~\eqref{eq:tamed-second-moment}; the second uses~\eqref{eq:mixed-bounds}
		and~\eqref{eq:tamed-stepsize-bounds}; and the third uses
		\eqref{eq:tamed-consensus-young}. Constants $B,G_2,H$ are given
		in~\eqref{eq:tamed-moment-constants}.
		
		For convenience, we set
		\begin{equation}\label{eq:tamed-CD}
			\widetilde C_D:=\max\left\{\tau D^0,
			\frac{a^2}{2\mu a-1}\left(2B+G_2+
			\frac{2H^2\sigma^2}{1-\sigma^2}\right)\right\}.
		\end{equation}
		We prove~\eqref{eq:tamed-stability-rates} by induction.
		It holds at $t=0$ because $\widetilde C_D\ge\tau D^0$.
		If $D^t\le\widetilde C_D/(t+\tau)$, then
		\begin{align*}
			D^{t+1}
			&\overset{\eqref{eq:tamed-D-recursion}}{\le}
			\left(1-\frac{2\mu a}{t+\tau}\right)\frac{\widetilde C_D}{t+\tau}
			+\left(2B+G_2+\frac{2H^2\sigma^2}{1-\sigma^2}\right)
			\frac{a^2}{(t+\tau)^2}\\
			&\overset{\eqref{eq:tamed-CD}}{\le}
			\left(1-\frac{2\mu a}{t+\tau}\right)\frac{\widetilde C_D}{t+\tau}
			+\frac{(2\mu a-1)\widetilde C_D}{(t+\tau)^2}\\
			&=\frac{\widetilde C_D}{t+\tau}-\frac{\widetilde C_D}{(t+\tau)^2}
			\le\frac{\widetilde C_D}{t+1+\tau},
		\end{align*}
		where the first inequality also uses~\eqref{eq:tamed-stepsize-bounds}.
		This proves~\eqref{eq:tamed-stability-rates}.
		
		Write $\widetilde{\m g}^t$ for the stacked directions
		$\widetilde{\m g}_i^t$. Applying $\m I-\m M$ to~\eqref{eq:tamed-algorithm} gives
		$
		(\m I-\m M)\m x^{t+1}
		=(\m W-\m M)\m x^t
		-\alpha^t(\m I-\m M)\widetilde{\m g}^t.
		$
		For $\sigma>0$, applying Young's inequality~\eqref{eq:pre-young}
		with $\eta=(1-\sigma^2)/(2\sigma^2)$ yields
		\begin{align}\label{eq:tamed-consensus-recursion}
			\Delta^{t+1}
			\le\frac{1+\eta}{n}\mathbb E\|(\m W-\m M)\m x^t\|^2
			+\frac{1+\eta^{-1}}n(\alpha^t)^2
			\mathbb E\|(\m I-\m M)\widetilde{\m g}^t\|^2
			\le\rho\Delta^t+c_WG_2(\alpha^t)^2,
		\end{align}
		where the second inequality uses~\eqref{eq:mixing},
		\eqref{eq:tamed-second-moment}, and $\|\m I-\m M\|_2\le1$, with
		$\rho=(1+\sigma^2)/2$ and $c_W=(1+\sigma^2)/(1-\sigma^2)$
		as in~\eqref{eq:linear-consensus-recursion}.
		For $\sigma=0$, $(\m W-\m M)\m x^t=\m0$, so
		\eqref{eq:tamed-consensus-recursion} holds with $\rho=1/2$ and $c_W=1$.
		Unrolling~\eqref{eq:tamed-consensus-recursion} gives
		\begin{equation}\label{eq:tamed-consensus-unrolled}
			\Delta^t\le\rho^t\Delta^0
			+c_WG_2\sum_{k=0}^{t-1}\rho^{t-1-k}(\alpha^k)^2.
		\end{equation}
		For $0\le k\le t$, the stepsize ratio satisfies
		\begin{equation*}
			\frac{\alpha^k}{\alpha^t}
			=\frac{t+\tau}{k+\tau}
			=1+\frac{t-k}{k+\tau}\le1+t-k.
		\end{equation*}
		Dividing~\eqref{eq:tamed-consensus-unrolled} by $(\alpha^t)^2$
		and setting $\ell=t-1-k$, we obtain
		\begin{align*}
			\frac{\Delta^t}{(\alpha^t)^2}
			\le\frac{\Delta^0}{(\alpha^0)^2}\rho^t
			\left(1+\frac t\tau\right)^2
			+c_WG_2\sum_{\ell=0}^{t-1}\rho^\ell(\ell+2)^2
			\le\frac{\Delta^0}{(\alpha^0)^2}R_\rho(\tau)+c_WG_2S_\rho,
		\end{align*}
		where $R_\rho(\tau):=\sup_{k\in\mathbb Z_{\ge0}}
		\rho^k(1+k/\tau)^2$ and
		$S_\rho=(4-3\rho+\rho^2)/(1-\rho)^3$.
		Indeed, for $\phi_\tau(u):=\rho^u(1+u/\tau)^2$ and
		$u_\rho(\tau):=\max\{0,2/\ln(1/\rho)-\tau\}$,
		\begin{equation*}
			\frac{\phi_\tau'(u)}{\phi_\tau(u)}
			=\ln\rho+\frac2{\tau+u}
			\begin{cases}
				>0,&0\le u<u_\rho(\tau),\\
				<0,&u>u_\rho(\tau),
			\end{cases}
		\end{equation*}
		and hence
		\begin{equation*}
			R_\rho(\tau)=\max\bigl\{
			\phi_\tau(\lfloor u_\rho(\tau)\rfloor),
			\phi_\tau(\lceil u_\rho(\tau)\rceil)\bigr\}<\infty,
			\qquad
			\sum_{\ell=0}^\infty\rho^\ell(\ell+2)^2=S_\rho.
		\end{equation*}
		Taking
		\begin{equation}\label{eq:tamed-CE}
			\widetilde C_E:=\frac{\Delta^0}{(\alpha^0)^2}R_\rho(\tau)+c_WG_2S_\rho
		\end{equation}
		proves~\eqref{eq:tamed-stability-rates1}.
		When $n=1$, $\Delta^t=0$ identically, and one may take $\widetilde C_E=0$.
	\end{proof}
	
	\subsection{Last-iterate convergence}\label{sec:tamed-last}
We next establish objective-gap bounds at each node's last
iterate.
As a first step, we combine the direction and taming-error
bounds in Lemma~\ref{lem:tamed-bias} with the consensus
estimate in Proposition~\ref{prop:tamed-stability} to derive
a one-step inequality for the expected objective gap at
the network average.
	
	\begin{lemma}[Tamed one-step bound]\label{lem:tamed-onestep}
		Under the conditions of Proposition~\ref{prop:tamed-stability}, let $\m u=\m z^*$ or let $\m u=\bar{\m x}^{t_0}$ be $\mathcal F_{t_0}$-measurable. Then, for every $t\ge t_0$,
		\begin{equation}\label{eq:tamed-onestep}
			\alpha^t\mathbb E[F(\bar{\m x}^t)-F(\m u)]
			\le\frac12\bigl(V^t(\m u)-V^{t+1}(\m u)\bigr)
			+K_P(\alpha^t)^2,
		\end{equation}
		where
		\begin{equation}\label{eq:KP}
			K_P:=\frac{G_2}{2}+B+H\sigma\sqrt{\widetilde C_E},
		\end{equation}
		with $G_2,B,H$ given by~\eqref{eq:tamed-moment-constants} and
		$\widetilde C_E$ by~\eqref{eq:tamed-CE}.
	\end{lemma}
	
	\begin{proof}
		Denote $\ell_t(\m u):=n^{-1}\sum_i\mathbb E[f_i(\m y_i^t)-f_i(\m u)]$
		and $d_t(\m u):=\tfrac12(V^t(\m u)-V^{t+1}(\m u))$.
		Use~\eqref{eq:tamed-algorithm} to expand $V^{t+1}(\m u)$
		from~\eqref{eq:reference-energy}. Since
		$\m W(\m1\otimes\m u)=\m1\otimes\m u$ and $\|\m W\|_2\le1$,
        \begin{equation}\label{eq:tamed-reference-expansion}
		\begin{aligned}
			V^{t+1}(\m u)
			={}&\frac1n\mathbb E\|\m W\m x^t-\m1\otimes\m u\|^2
			-\frac{2\alpha^t}{n}\sum_i\mathbb E
			\langle\widetilde{\m g}_i^t,\m y_i^t-\m u\rangle+\frac{(\alpha^t)^2}{n}\sum_i\mathbb E\|\widetilde{\m g}_i^t\|^2\\
			\le{}&V^t(\m u)-\frac{2\alpha^t}{n}\sum_i\mathbb E
			\langle\widetilde{\m g}_i^t,\m y_i^t-\m u\rangle+G_2(\alpha^t)^2,
		\end{aligned}
        \end{equation}
		where the inequality also uses~\eqref{eq:tamed-second-moment}.
		Rearranging~\eqref{eq:tamed-reference-expansion} gives
		\begin{equation}\label{eq:tamed-reference-energy}
			\frac{\alpha^t}{n}\sum_i\mathbb E
			\langle\widetilde{\m g}_i^t,\m y_i^t-\m u\rangle
			\le d_t(\m u)+\frac{G_2}{2}(\alpha^t)^2.
		\end{equation}
		Since $\m y_i^t-\m u$ is $\mathcal F_t$-measurable,
		\begin{align}\label{eq:tamed-local-gap-inner-product}
			\frac1n\sum_i\mathbb E\langle\m g_i^t,\m y_i^t-\m u\rangle
			\overset{\eqref{eq:unbiased-subgradient}}{=}
			\frac1n\sum_i\mathbb E\langle\m h_i(\m y_i^t),\m y_i^t-\m u\rangle
			\overset{\eqref{eq:strong-convexity}}{\ge}\ell_t(\m u).
		\end{align}
		Substituting $\m g_i^t=\widetilde{\m g}_i^t+\m b_i^t$ from
		\eqref{eq:taming-bias} into~\eqref{eq:tamed-local-gap-inner-product} gives
		\begin{align}\label{eq:tamed-local-onestep}
			\alpha^t\ell_t(\m u)
			\le\frac{\alpha^t}{n}\sum_i\mathbb E
			\langle\widetilde{\m g}_i^t,\m y_i^t-\m u\rangle
			+\frac{\alpha^t}{n}\sum_i\mathbb E
			\langle\m b_i^t,\m y_i^t-\m u\rangle\le d_t(\m u)+\left(\frac{G_2}{2}+B\right)(\alpha^t)^2,
		\end{align}
		where the second inequality uses~\eqref{eq:tamed-reference-energy}
		and~\eqref{eq:tamed-second-moment}.
		Further, applying~\eqref{eq:strong-convexity} at $\bar{\m x}^t$ yields
		\begin{align*}
			\alpha^t\mathbb E[F(\bar{\m x}^t)-F(\m u)]
			&\le\alpha^t\ell_t(\m u)-\frac{\alpha^t}{n}\sum_i\mathbb E
			\langle\m h_i(\bar{\m x}^t),\m y_i^t-\bar{\m x}^t\rangle\\
			&\le d_t(\m u)+\left(\frac{G_2}{2}+B\right)(\alpha^t)^2
			+\alpha^tH\sqrt{\Delta_y^t}\\
			&\overset{\eqref{eq:mixed-bounds}}{\le}
			d_t(\m u)+\left(\frac{G_2}{2}+B\right)(\alpha^t)^2
			+\alpha^tH\sigma\sqrt{\Delta^t}\\
			&\overset{\eqref{eq:tamed-stability-rates1}}{\le}
			d_t(\m u)+\left(\frac{G_2}{2}+B+H\sigma\sqrt{\widetilde C_E}\right)
			(\alpha^t)^2,
		\end{align*}
		where the second inequality uses~\eqref{eq:tamed-local-onestep},
		Cauchy--Schwarz inequality~\eqref{eq:pre-cs}, and
		\eqref{eq:tamed-average-subgradient-moment}.
		Using the definition of $K_P$ in~\eqref{eq:KP} gives~\eqref{eq:tamed-onestep}.
	\end{proof}
	
	\begin{theorem}[Last-iterate objective bound under polynomial residual growth]\label{thm:tamed-last}
		\rev{Under Assumptions~\ref{as:network} and~\ref{as:polynomial-oracle},
			if $2\mu a>1$ and $\tau\ge\tau_0$ with $\tau_0$ from~\eqref{eq:tamed-shift},
			then the following bound holds for every $T\ge1$ and node $i$.}
		\begin{equation}\label{eq:tamed-last-rate}
			\mathbb E[F(\m x_i^T)]-F^*
			\le C_{\mathrm{last}}^{\mathrm{poly}}
			\frac{1+\ln(T+\tau)}{T+\tau},
		\end{equation}
		where one may take $C_{\mathrm{last}}^{\mathrm{poly}}:=A_{\rm P}+2S_{\rm P}+L_{\rm P}$ with
		{\revisioncolor
			\begin{equation*}
				A_{\rm P}:=\tau\left(\frac{\widetilde C_D}{a}+K_Pa\right),\quad 
				S_{\rm P}:=\frac{a\widetilde C_E}{2}+\frac{2\widetilde C_D}{a}+K_Pa,\quad
				L_{\rm P}:=aH_{\rm loc}\sqrt{n\widetilde C_E}.
		\end{equation*}}
		Here $\widetilde C_D$, $\widetilde C_E$, $K_P$, and $H_{\rm loc}$ are given by~\eqref{eq:tamed-CD}, \eqref{eq:tamed-CE}, \eqref{eq:KP}, and \eqref{eq:tamed-local-subgradient-constant}.
	\end{theorem}
	
	\begin{proof}
		Denote $q^t:=\mathbb E[F(\bar{\m x}^t)]-F^*$ and
		$w_t:=1/(2\alpha^t)=(t+\tau)/(2a)$.
		By dividing~\eqref{eq:tamed-onestep} with $\m u=\m z^*$
		by $\alpha^t$, summing from $t=0$ to $T$, and using
		$w_t-w_{t-1}=1/(2a)$, we obtain
        \begin{equation}\label{eq:tamed-average}
		\begin{aligned}
			\sum_{t=0}^Tq^t
			&\overset{\eqref{eq:tamed-onestep}}{\le}
			\sum_{t=0}^Tw_t(D^t-D^{t+1})+K_P\sum_{t=0}^T\alpha^t
			\\
			&=w_0D^0+\sum_{t=1}^T(w_t-w_{t-1})D^t
			-w_TD^{T+1}+K_P\sum_{t=0}^T\alpha^t\\
			&\le\frac\tau{2a}D^0+\frac1{2a}\sum_{t=1}^TD^t
            +K_Pa\sum_{t=0}^T\frac1{t+\tau}\overset{\eqref{eq:tamed-stability-rates}}{\le}
			\left(\frac{\widetilde C_D}{a}+K_Pa\right)
			\bigl(1+\ln(T+\tau)\bigr).
		\end{aligned}
        \end{equation}
		Dividing~\eqref{eq:tamed-average} by $T+1$ and using
		$(T+\tau)/(T+1)\le\tau$, we obtain
		\begin{equation}\label{eq:tamed-average-term}
			\frac1{T+1}\sum_{t=0}^Tq^t
			\le\tau\left(\frac{\widetilde C_D}{a}+K_Pa\right)
			\frac{1+\ln(T+\tau)}{T+\tau}.
		\end{equation}
		For each $j\in\{1,\ldots,T\}$, set $r:=T-j$ and use the
		$\mathcal F_r$-measurable reference $\m u=\bar{\m x}^r$
		in~\eqref{eq:tamed-onestep}. By~\eqref{eq:DDelta-linear},
		\eqref{eq:reference-energy}, and~\eqref{V_D},
		\begin{equation}\label{eq:tamed-reference-distance}
			V^r(\bar{\m x}^r)=\Delta^r,
			\qquad
			V^t(\bar{\m x}^r)\le2D^t+2D^r\quad(t\ge r).
		\end{equation}
		Dividing~\eqref{eq:tamed-onestep} with $\m u=\bar{\m x}^r$
		by $\alpha^t$ and summing over $t=r,\ldots,T$, we obtain
		\begin{align}
			\sum_{t=r}^T(q^t-q^r)
			&\overset{\eqref{eq:tamed-onestep}}{\le}
			\sum_{t=r}^Tw_t\bigl(V^t(\bar{\m x}^r)-V^{t+1}(\bar{\m x}^r)\bigr)
			+K_P\sum_{t=r}^T\alpha^t\label{eq:tamed-suffix}\\
			&=w_rV^r(\bar{\m x}^r)
			+\sum_{t=r+1}^T(w_t-w_{t-1})V^t(\bar{\m x}^r)
			-w_TV^{T+1}(\bar{\m x}^r)+K_P\sum_{t=r}^T\alpha^t\notag\\
			&\overset{\eqref{eq:tamed-reference-distance}}{\le}
			w_r\Delta^r+\frac1{2a}\sum_{t=r+1}^T
			V^t(\bar{\m x}^r)+K_P\sum_{t=r}^T\alpha^t\notag\\
			&\le\frac{a\widetilde C_E}{2(r+\tau)}
			+\frac{2\widetilde C_D\,j}{a(r+\tau)}
			+\frac{K_Pa(j+1)}{r+\tau}\le S_{\rm P}\frac{j+1}{r+\tau},\notag
		\end{align}
		where the second inequality uses $w_t-w_{t-1}=1/(2a)$ and
		$V^{T+1}(\bar{\m x}^r)\ge0$; the third uses
		\eqref{eq:tamed-reference-distance}, \eqref{eq:tamed-stability-rates},
		and~\eqref{eq:tamed-stability-rates1}; and the last uses the definition of $S_{\rm P}$.
		
		Substituting~\eqref{eq:tamed-suffix} into~\eqref{eq:last-bridge} yields
		\begin{equation}\label{eq:tamed-average-last}
        \begin{aligned}
			q^T
			&\le\frac1{T+1}\sum_{t=0}^Tq^t
			+S_{\rm P}\sum_{j=1}^T\frac1{j(T+\tau-j)}\\
			&=\frac1{T+1}\sum_{t=0}^Tq^t
			+\frac{S_{\rm P}}{T+\tau}\sum_{j=1}^T
			\left(\frac1j+\frac1{T+\tau-j}\right)\\
			&\le\frac1{T+1}\sum_{t=0}^Tq^t
			+\frac{2S_{\rm P}\bigl(1+\ln(T+\tau)\bigr)}{T+\tau}\overset{\eqref{eq:tamed-average-term}}{\le}
			(A_{\rm P}+2S_{\rm P})\frac{1+\ln(T+\tau)}{T+\tau},
		\end{aligned}
        \end{equation}
		where the second inequality uses $\tau\ge1$ and
		$\sum_{j=1}^Tj^{-1}\le1+\ln T\le1+\ln(T+\tau)$.
		
		It remains to pass from the network average to node $i$.
		Since $n^{-1}\sum_j\m h_j(\m x_i^T)\in\partial F(\m x_i^T)$,
		applying convexity at $\m x_i^T$ gives
		\begin{align*}
			\mathbb E[F(\m x_i^T)-F(\bar{\m x}^T)]
			&\le\mathbb E\left\langle\frac1n\sum_j\m h_j(\m x_i^T),
			\m x_i^T-\bar{\m x}^T\right\rangle\\
			&\le H_{\rm loc}
			\bigl(\mathbb E\|\m x_i^T-\bar{\m x}^T\|^2\bigr)^{1/2}\le H_{\rm loc}\sqrt{n\widetilde C_E}\,\alpha^T
			=\frac{L_{\rm P}}{T+\tau},
		\end{align*}
		where the second inequality uses Cauchy--Schwarz inequality~\eqref{eq:pre-cs}
		and~\eqref{eq:tamed-local-subgradient-constant}; and the third uses
		\eqref{eq:tamed-stability-rates1}.
		Adding this estimate to~\eqref{eq:tamed-average-last} and using
		$1+\ln(T+\tau)\ge1$ yields~\eqref{eq:tamed-last-rate}.
	\end{proof}

	\noindent\textit{Centralized specialization.}
	If $n=1$ and $\widetilde{\m W}=[1]$, then
	$\Delta^t=\Delta_y^t=0$. Theorems~\ref{thm:linear-last} and
	\ref{thm:tamed-last} therefore give centralized last-iterate guarantees for
	the original and residual-tamed stochastic subgradient updates, respectively.
	
	\FloatBarrier
\section{Numerical experiments}\label{sec:numerical-experiments}
We use synthetic problems to examine last-iterate convergence under
linear growth and the effect of taming only the residual while retaining
the full update of the strongly monotone linear term.
We then compare Residual-tamed DSG
(Algorithm~\ref{alg:residual-tamed}) with tamed and clipped methods on
nonsmooth quartic regression.

\subsection{Common settings}\label{sec:exp-protocol}
All methods return the last local
iterate $\m x_i^T$ after $T$ updates. Each update uses one oracle
evaluation per node and one communication round in the decentralized
settings. For each stochastic setting, we perform $30$ independent runs
with fixed objectives and initial values, using the same random samples
across methods. Expectations are estimated over these runs.

Let $\m x_{\rm ref}$ denote the exact minimizer for the synthetic
problems or a numerical reference solution for the regression problem.
We report the worst-node expected objective gap and the
root-mean-square (RMS) distance,
\[
 \max_i\{\mathbb E[F(\m x_i^t)]-F(\m x_{\rm ref})\},
 \qquad
 \left(\frac1n\sum_i\mathbb E\|\m x_i^t-\m x_{\rm ref}\|^2\right)^{1/2}.
\]
All distance curves and table entries below use this RMS quantity.
\subsection{Synthetic experiments}\label{sec:exp-synthetic}
The local objectives are
\[
 f_i(\m x)=\tfrac12\|\m u\|^2
 +\tfrac{\lambda\kappa_i}{4}\sum_{j=1}^{p}u_j^4
 +\eta\|\m u\|_1+\m a_i\tr\m u,
\]
where $\m u=\m x-\m z^*$, $n^{-1}\sum_i\m a_i=\m0$,
$\kappa_i=1/2+i/(n+1)$, and $\m z^*=\m1_p/\sqrt p$.
Since $n^{-1}\sum_i\kappa_i=1$, the global minimizer is $\m z^*$ and
$F^*=0$. The stochastic oracle is
\[
 \m g_i(\m x,\xi_i)=\m u+\lambda\kappa_i c_i\m u^{\odot3}
       +\eta\operatorname{sgn}(\m u)+\m a_i+\m\varepsilon_i,
\]
where $\operatorname{sgn}(\m u)
=\bigl(\operatorname{sgn}(u_1),\ldots,\operatorname{sgn}(u_p)\bigr)\tr$, $c_i\sim\operatorname{Unif}\!\left(\left\{\tfrac12,\tfrac32\right\}\right)$, and
$\m\varepsilon_i\sim\operatorname{Unif}(\{-0.25,0.25\}^{p})$.
These coefficients and noise are independent, with fresh draws at each
update. This oracle is conditionally unbiased and samplewise $1$-strongly
monotone. The cases $\lambda=0$ and $\lambda=1$ satisfy the linear-growth
and polynomial-residual models, respectively; the latter fits Assumption \ref{as:polynomial-oracle} with $q=3$ and $P=10$.

Unless specified otherwise, $p=10$, $n=20$, $\eta=0.1$, and
$h^2:=n^{-1}\sum_i\|\m a_i\|^2=1$. We center fixed Gaussian vectors and
rescale them to construct the $\m a_i$. Initial values are
$
 \m x_i^0=\m z^*+R\m v+0.1\m v_i,
 \; \|\m v\|=\|\m v_i\|=1,
$
where the unit vectors are normalized fixed Gaussian draws and $R=10$
unless specified otherwise. The graph is a ring, a $4\times5$ grid, or a complete
graph. For adjacent distinct nodes,
$\widetilde W_{ij}=1/(2\max\{d_i,d_j\})$, with diagonal weights chosen to
make each row sum to one. The corresponding $\sigma$ values are $0.9755$,
$0.9445$, and $0.4737$. For $n=1$, $\widetilde{\m W}=[1]$ and
$\m a_1=\m0$.

\subsubsection{Linear growth}
\begin{figure}[htbp]\centering
\includegraphics[width=\linewidth]{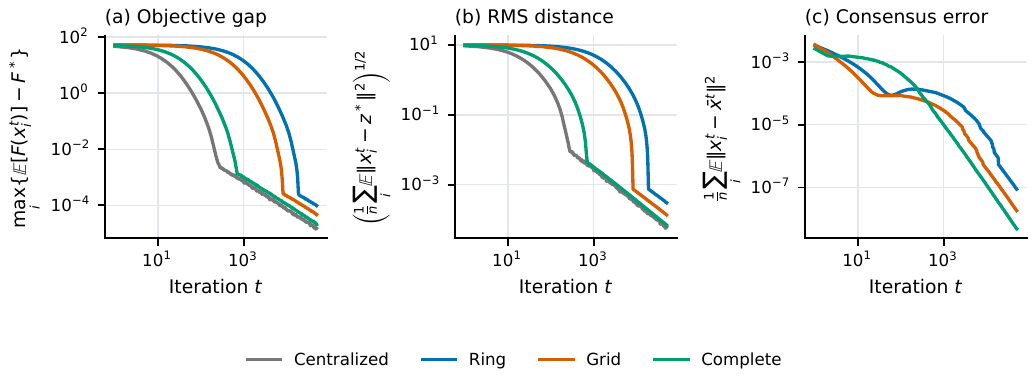}
\caption{Original DSG under linear growth, with shifts given in
Table~\ref{tab:exp-linear}. The centralized mean-square consensus error
is zero and is omitted from the logarithmic plot.}
\label{fig:exp-linear}
\end{figure}

We set $\lambda=0$, use Algorithm~\ref{alg:standard-dsgd}, and perform
$T=50000$ updates. In addition to the RMS distance defined above,
we report the mean-square consensus error
\[
 \frac1n\sum_i\mathbb E\|\m x_i^t-\bar{\m x}^t\|^2.
\]
For $\mu=1$, growth constants are $G_1^2=2$ and
$G_0^2=6(\eta^2p+\max_i\|\m a_i\|^2+0.25^2p)$.
Using $B_1$ from \eqref{eq:linear-constants}, we choose
$\gamma=\lceil\max\{4,4B_1\}\rceil-1$ separately for each graph.
These choices satisfy \eqref{eq:gamma-linear}.
Figure~\ref{fig:exp-linear} shows that networks with larger spectral
gaps $1-\sigma$ achieve smaller objective gaps, RMS distances,
and mean-square consensus errors, with performance closer to the centralized
baseline. Table~\ref{tab:exp-linear} reports the errors after $T$ updates.
\begin{table}[!htbp]\centering\small
\caption{Original DSG after $T=50000$ updates.}
\label{tab:exp-linear}
\setlength{\tabcolsep}{5pt}
\renewcommand{\arraystretch}{1.08}
\begin{tabular}{lrrrr}\toprule
Setting & $\gamma$ & Objective gap & RMS distance & \shortstack{Mean-square\\consensus error}\\\midrule
Centralized ($n=1$) & 39 & $1.5145\times 10^{-5}$ & $6.1807\times 10^{-5}$ & $0$ \\
Ring & 2591 & $9.6984\times 10^{-5}$ & $3.0602\times 10^{-4}$ & $8.8121\times 10^{-8}$ \\
Grid & 1129 & $4.6353\times 10^{-5}$ & $1.3651\times 10^{-4}$ & $1.8088\times 10^{-8}$ \\
Complete & 97 & $2.0570\times 10^{-5}$ & $7.0206\times 10^{-5}$ & $4.7541\times 10^{-9}$ \\
\bottomrule\end{tabular}
\end{table}

\FloatBarrier
\subsubsection{Effect of preserving the linear term}\label{sec:exp-linear-component}
We set $\lambda=1$ on the $20$-node grid and compare taming the full
stochastic direction with taming only the residual. Both methods use
the same function $\psi$ and evaluate the oracle at their own mixed
iterate $\m y_i^t$. With $\mathcal A_i(\m x)=\m x$ and
$\m r_i^t=\m g_i^t-\m y_i^t$, the directions are
\[
\begin{aligned}
 \widetilde{\m g}_{i,\mathrm{full}}^t
 &=\psi(\sqrt{\alpha^t}\|\m g_i^t\|)\m g_i^t,\\
 \widetilde{\m g}_{i,\mathrm{res}}^t
 &=\m y_i^t+\psi(\sqrt{\alpha^t}\|\m r_i^t\|)\m r_i^t.
\end{aligned}
\]
These define Gradient-tamed DSG and Residual-tamed DSG, respectively.
We test all $20$ combinations of
$R\in\{1,10,100,1000\}$ and $\gamma\in\{8,32,128,512,2048\}$,
using $\alpha^t=2/(t+1+\gamma)$ and $T=5000$ updates.

\begin{figure}[!htbp]\centering
 \includegraphics[width=\linewidth]{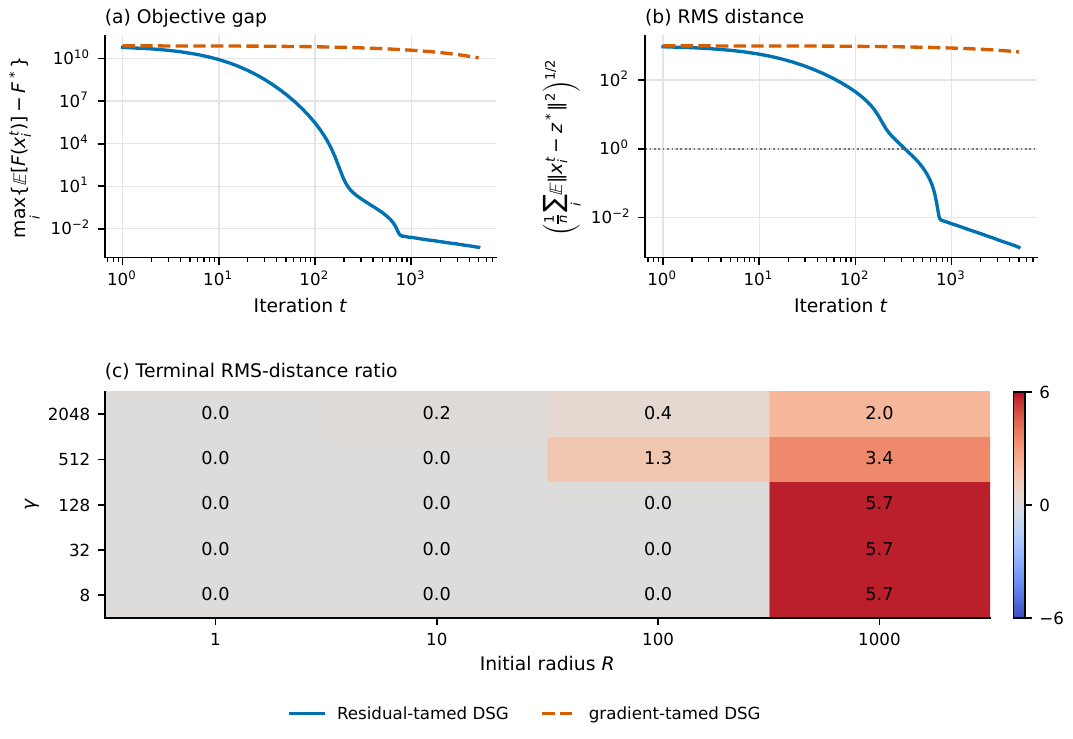}
\caption{Objective gap and RMS distance for $R=1000$, $\gamma=32$ (top),
and $\mathcal Q(R,\gamma)$ over all $20$ parameter combinations (bottom).}
\label{fig:exp-poly}
\end{figure}

Figure~\ref{fig:exp-poly} (a) and (b) show the convergence curve of Gradient-tamed DSG and Residual-tamed DSG for
$R=1000$ and $\gamma=32$, and Table~\ref{tab:exp-poly} reports their terminal RMS distances after $T=5000$ updates and return iterations for a given accuracy. Figure~\ref{fig:exp-poly} (c) compares all $20$ combinations
using the log ratio of terminal RMS distances,
\[
\mathcal Q(R,\gamma):=\log_{10}\!\left(
\frac{\left(\frac1n\mathbb E\|\m x_{\mathrm{full}}^{5000}
      -\m1_n\otimes\m z^*\|^2\right)^{1/2}}
     {\left(\frac1n\mathbb E\|\m x_{\mathrm{res}}^{5000}
      -\m1_n\otimes\m z^*\|^2\right)^{1/2}}
\right).
\]

For $R=1000$, Residual-tamed DSG yields smaller terminal
distances for all five shifts; for $R=1$, the two methods attain nearly
equal terminal distances. These results illustrate the benefit of
preserving the linear term when the initial iterates are far
from the minimizer.

\begin{table}[!htbp]\centering\small
\caption{Terminal RMS distances and return iterations
for $R=1000$ and $T=5000$.}
\label{tab:exp-poly}
\renewcommand{\arraystretch}{1.08}
\begin{tabular}{rrrrr}\toprule
 & \multicolumn{2}{c}{RMS distance} & \multicolumn{2}{c}{Return iterations}\\
\cmidrule(lr){2-3}\cmidrule(lr){4-5}
$\gamma$ & \shortstack{gradient-tamed\\DSG} & \shortstack{Residual-tamed\\DSG} & \shortstack{gradient-tamed\\DSG} & \shortstack{Residual-tamed\\DSG}\\\midrule
8 & $6.4944\times10^{2}$ & $1.3690\times10^{-3}$ & $>5000$ & 99 \\
32 & $6.6310\times10^{2}$ & $1.3626\times10^{-3}$ & $>5000$ & 330 \\
128 & $6.8898\times10^{2}$ & $1.3371\times10^{-3}$ & $>5000$ & 1050 \\
512 & $7.3417\times10^{2}$ & $2.7091\times10^{-1}$ & $>5000$ & 3213 \\
2048 & $8.0129\times10^{2}$ & $7.3262\times10^{0}$ & $>5000$ & $>5000$ \\
\bottomrule\end{tabular}
\par\smallskip
\begin{minipage}{\linewidth}\footnotesize
Return iteration: the first recorded iteration from which the
RMS distance remains at most $1$ through $T$.
\end{minipage}
\end{table}

\FloatBarrier

\subsection{Nonsmooth quartic regression}\label{sec:exp-news20}
We use the \textbf{news20.binary} dataset from LIBSVM, which contains $19996$
samples in $\mathbb R^{1355191}$. 
The local objectives are
\begin{equation}\label{eq:news20-objective}
 f_i(\m x)=\frac1{|\mathcal S_i|}\sum_{j\in\mathcal S_i}
 \frac14\big[(\m b_j\tr\m x-y_j)^4-\kappa^4\big]_+
 +\frac{\lambda_{\rm reg}}2\|\m x\|^2,
 \qquad \kappa=0.95,\quad\lambda_{\rm reg}=0.1.
\end{equation}
The global objective is $F=n^{-1}\sum_i f_i$. The sample loss is
convex and nonsmooth at $|\m b_j\tr\m x-y_j|=\kappa$. For a sampled
pair $(\m b,y)$, set $e=\m b\tr\m x-y$ and use
$\mathcal A_i(\m x)=\lambda_{\rm reg}\m x$,
 $\m r_i(\m x;\m b,y)=e^3\m b\,\mathbf 1_{\{|e|>\kappa\}}$,
 $\m g_i=\mathcal A_i+\m r_i$.
The residual is samplewise monotone, with
$\|\m r_i(\m x;\m b,y)\|\le(1+\|\m x\|)^3$ since
$\|\m b\|\le1$ and $|y|=1$. Thus the problem satisfies the
polynomial-residual model with $q=3$, $P=10$, and
$\mu=\lambda_{\rm reg}$.

The graph is an eight-node ring with
$\widetilde W_{ii}=1/2$ and $\widetilde W_{i,i\pm1}=1/4$, with cyclic
indices.
We compare Residual-tamed DSG with the Tamed DSGD method from
\citet{eisenmann2022sublinear} and the Clipped DSGD method from
\citet{mai2021stability}. All three evaluate the oracle at their own
mixed iterate $\m y_i^t=\sum_j\widetilde W_{ij}\m x_j^t$.
For $\m g_i^t=\mathcal A_i(\m y_i^t)+\m r_i^t$, their directions are
\begin{align*}
 \m d_{i,\rm res}^t&=\mathcal A_i(\m y_i^t)
       +\psi(\sqrt{\alpha^t}\|\m r_i^t\|)\m r_i^t, \qquad
 \m d_{i,\rm tame}^t=\frac{\m g_i^t}{1+\alpha^t\|\m g_i^t\|},\\
 \m d_{i,\rm clip}^t&=\operatorname{clip}\left(\m g_i^t,
       \frac2{\sqrt{\alpha^t}}\right),\qquad
 \operatorname{clip}(\m g,c)=\frac{c\m g}{\max\{c,\|\m g\|\}} .
\end{align*}
Each method updates $\m x_i^{t+1}=\m y_i^t-\alpha^t\m d_i^t$
with $\alpha^t=20/(t+32)$ for $t=0,\ldots,T-1$ and $T=20000$.
We compute a reference solution $\m x_{\rm ref}$ for
\eqref{eq:news20-objective} using the full data. The reference objective is
$F(\m x_{\rm ref})=0.0393$, with a primal--dual gap of
$3.41\times10^{-11}$. All nodes start at
$\m x_i^0=\m x_{\rm ref}+R\m v$, where $\m v$ is a fixed random unit
vector and $R\in\{100,1000\}$.

\begin{figure}[htbp]\centering
\includegraphics[width=\linewidth]{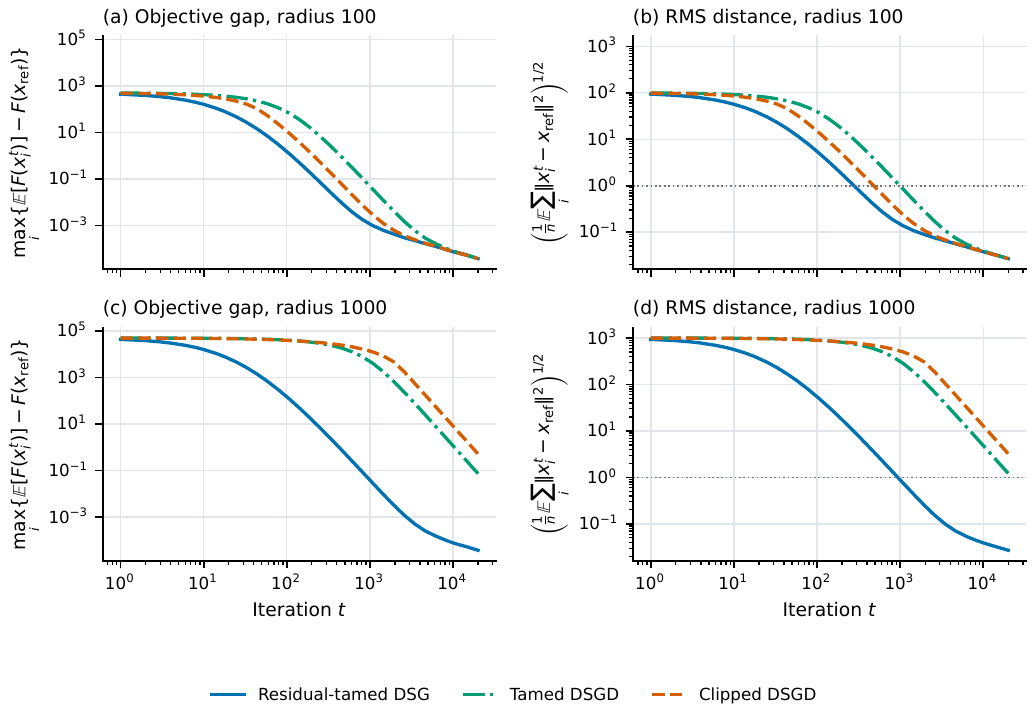}
\caption{Comparisons on nonsmooth quartic regression \eqref{eq:news20-objective}.}
\label{fig:exp-news20}
\end{figure}

Figure~\ref{fig:exp-news20} and Table~\ref{tab:exp-news20} show that
all three methods attain similar terminal accuracy for $R=100$.
For $R=1000$, Residual-tamed DSG is significantly superior to Tamed DSGD, and Clipped DSGD in terms of considered two performance metrics.

\begin{table}[!htbp]\centering\small
\caption{Terminal errors and return iterations for nonsmooth
quartic regression \eqref{eq:news20-objective} after $T=20000$ updates.}
\label{tab:exp-news20}
\setlength{\tabcolsep}{4pt}
\renewcommand{\arraystretch}{1.08}
\begin{tabular}{rlrrr}\toprule
$R$ & Method & Objective gap & RMS distance & {Return iteration}\\\midrule
100 & Residual-tamed DSG & $3.7251\times10^{-5}$ & $0.02687$ & 279\\
    & Tamed DSGD          & $3.7637\times10^{-5}$ & $0.02701$ & 992\\
    & Clipped DSGD        & $3.7338\times10^{-5}$ & $0.02690$ & 480\\\midrule
1000 & Residual-tamed DSG & $3.7517\times10^{-5}$ & $0.02697$ & 938\\
     & Tamed DSGD          & $7.4464\times10^{-2}$ & $1.22033$ & $>20000$\\
     & Clipped DSGD        & $5.2093\times10^{-1}$ & $3.22774$ & $>20000$\\\bottomrule
\end{tabular}
\par\smallskip
\begin{minipage}{\linewidth}\footnotesize
Return iteration: the first recorded iteration from which the
RMS distance remains at most $1$ through $T$.
\end{minipage}
\end{table}
\FloatBarrier

	\FloatBarrier
	
	\section{Conclusion}\label{sec:conclusion}
This paper established last-local-iterate convergence
for decentralized stochastic subgradient methods with strongly
convex, possibly nonsmooth local objectives on $\R^p$.
Under the respective growth and moment assumptions, the original
DSG method under linear oracle growth and the residual-tamed DSG
method under polynomial residual growth both attain an
$\mathcal O(\log T/T)$ expected objective gap at every node's last
iterate, using shifted stepsizes without projection.
The results also cover centralized stochastic subgradient methods.

The residual-taming technique preserves the stabilizing effect
of a known strongly monotone component while applying a carefully designed taming function to limiting the updates
generated by a polynomially growing residual.
This separation is central to establishing uniform iterate moment
bounds and controlling the bias introduced by taming.
Together with consensus estimates, we further establish last-iterate
objective guarantees despite the absence of uniformly bounded
stochastic subgradients.
The numerical results further illustrate the benefit of preserving
the strongly monotone component, particularly when the initial
iterates are far from the minimizer.

Future work includes designing stepsize schedules that remove
the logarithmic factor under the same growth conditions and
relaxing the samplewise monotonicity requirement on the residuals.
	
	\bibliography{refs}
	
\end{document}